\documentclass[12pt]{amsart}
\usepackage{fullpage}
\usepackage[T1]{fontenc}
\usepackage{lmodern}
\usepackage{amsmath,amssymb,amsthm}
\usepackage{microtype}
\usepackage[hidelinks]{hyperref}

\hypersetup{pdftitle={The regularity function of symbolic powers of homogeneous ideals},pdfauthor={T\`ai Huy H\`a and Tran Nam Trung}}

\numberwithin{equation}{section}

\newtheorem{theorem}{Theorem}[section]
\newtheorem{lemma}[theorem]{Lemma}
\newtheorem{proposition}[theorem]{Proposition}
\newtheorem{corollary}[theorem]{Corollary}
\theoremstyle{definition}
\newtheorem{question}[theorem]{Question}
\newtheorem{conjecture}[theorem]{Conjecture}
\newtheorem{notation}[theorem]{Notation}
\newtheorem{remark}[theorem]{Remark}
\newtheorem{example}[theorem]{Example}
\DeclareMathOperator{\reg}{reg}
\DeclareMathOperator{\Ass}{Ass}
\DeclareMathOperator{\Min}{Min}
\DeclareMathOperator{\Frac}{Frac}
\DeclareMathOperator{\End}{end}
\DeclareMathOperator{\ord}{ord}
\DeclareMathOperator{\coker}{coker}
\newcommand{\kk}{\Bbbk}

\title[The regularity function of symbolic powers]{The regularity function of symbolic powers of homogeneous ideals}
\author{T\`ai Huy H\`a}
\address{Department of Mathematics, Tulane University, New Orleans, Louisiana, USA}
\email{tha@tulane.edu}

\author{Tran Nam Trung}
\address{Institute for Artificial Intelligence, VNU University of Engineering and Technology, Hanoi, Vietnam}
\email{tntrung@vnu.edu.vn}

\date{}

\subjclass[2020]{Primary 13D45; Secondary 13D02, 13A15, 14J27}
\keywords{Castelnuovo--Mumford regularity, symbolic powers, asymptotic regularity, syzygies, cubic pencils}

\begin{document}

\begin{abstract}
We give a negative answer to the long-standing question of Herzog, Hoa and Trung~\cite{HHT} on the asymptotic regularity of symbolic powers. In characteristic zero, the nonradical ideal proposed by H\`a, Nguyen and Nguyen~\cite{HNN} is shown to have a regularity function given by a quadratic quasi-polynomial with leading term $n^2/4$. Its value at every $n$ equals the conjectured lower bound. Over an arbitrary field, we construct a homogeneous prime ideal $P$ for which both $\reg P^{(n)}$ and the largest degree of a minimal generator of $P^{(n)}$ are $4n^2/3+O(n)$. Over $\mathbb C$, the resulting integral surface also disproves Niu's conjecture~\cite{Niu}.

\end{abstract}
\maketitle
\enlargethispage{2pt}

\section{Introduction}\label{sec:introduction}

Let $J$ be a nonzero proper homogeneous ideal in a standard graded polynomial ring $A$ over a field $\kk$. Cutkosky, Herzog and Trung~\cite{CHT} and Kodiyalam~\cite{Kod} independently established that the Castelnuovo--Mumford \emph{regularity} of $J^n$ is asymptotically a linear function for $n \gg 0$. In particular, $\reg J^n/n$ converges to an integer. Saturating the ordinary powers with respect to the irrelevant ideal still gives a finite limit, i.e., $\lim\limits_{n \rightarrow \infty} \reg((J^n)^{\mathrm{sat}})/n$ exists and is finite, as shown by Cutkosky, Ein and Lazarsfeld~\cite[Theorem~3.2]{CEL}. Furthermore, an example of Cutkosky~\cite{Cut} exhibits that this latter limit can be irrational.

For a graded family of homogeneous ideals $(J_n)_{n\ge0}$, its \emph{asymptotic regularity} is the limit $\lim_{n\to\infty}\reg J_n/n$, when it exists~\cite{HNN}. For the family of symbolic powers of $J$, i.e., $J^{(0)}=A$ and $J^{(n)}=\bigcap_{\mathfrak p\in\Min(A/J)}(J^nA_{\mathfrak p}\cap A)$ for $n\ge1$, Herzog, Hoa and Trung~\cite[Question~2 and the discussion following it]{HHT} asked the following question.

\begin{question}[Herzog--Hoa--Trung]\label{ques:HHT}
Does $\lim_{n\to\infty}\reg J^{(n)}/n$ exist as a finite real number? More weakly, do there exist constants $c$ and $e$, depending on $J$, such that $\reg J^{(n)}\le cn+e$ for all $n\ge1$?
\end{question}

In this paper, we show that the answer to Question~\ref{ques:HHT} is negative. In fact, $\reg J^{(n)}/n$ can tend to infinity even when $J$ is a prime ideal. In characteristic zero, the proposed exampe of H\`a, Nguyen and Nguyen~\cite[Sections~9 and~12]{HNN} is a nonradical ideal $I$, for which we prove that $\reg I^{(n)}=n^2/4+O(n)$. Furthermore, over an arbitrary field, we construct a prime homogeneous ideals $P$, from a pencil of plane cubics, for which $\reg P^{(n)}=4n^2/3+O(n)$. Both ideals have height two in a polynomial ring in five variables. In each case, a minimal generator accounts for the quadratic term.

\subsection{The main results}
Let $\kk$ be a field of characteristic zero. Consider the ideal $I$ proposed by H\`a, Nguyen and Nguyen~\cite[Section~9]{HNN}, given by
\begin{equation}\label{eq:example}
 \begin{gathered}
 T=\kk[a,b],\; R=T[x,y],\; S=R[z],\\
 Q=(x^3,y^3),\; f=axy-b(x^2+y^2),\text{ and } I=QS\cap(f,z).
 \end{gathered}
\end{equation}
Both components of $I$ are complete intersections. By \cite[Lemma~9.1]{HNN}, $I^{(n)}=Q^nS\cap(f,z)^n$. This is a primary decomposition with two components of height two. In particular, $I^{(n)}$ is saturated. The regularity of the ordinary powers of each component is linear in $n$. For the intersection, our first main result determines the regularity and the degrees responsible for its growth.
Let $d(J)$ denote the largest degree of a minimal homogeneous generator of a nonzero ideal $J$. 

\begin{theorem}\label{thm:symbolic-intro}
Let $I$ be the ideal in~\eqref{eq:example}, over a field of characteristic zero. For every $n\ge1$ one has
\begin{equation}\label{eq:symbolic-formula}
 \reg_S I^{(n)}=d(I^{(n)})=\begin{cases}
 n^2/4+9n/2+1,&n\text{ even},\\[2pt]
 n^2/4+5n+3/4,&n\text{ odd}.
 \end{cases}
\end{equation}
\end{theorem}

To relate this formula to the original conjectures of \cite{HNN}, set
\begin{equation}\label{eq:g}
 g(2h)=h^2+3h-1 \text{ and } g(2h+1)=h^2+5h+1.
\end{equation}
H\`a, Nguyen and Nguyen~\cite[Conjectures~12.1--12.2]{HNN} predicted that $$\reg_R(Q^n+(f^n))=3n+g(n)+1 \text{ and } \reg_S I^{(n)}\ge3n+g(n)+2.$$
Theorem~\ref{thm:sum} proves the formula for the sum $Q^n + (f^n)$. For the symbolic power $I^{(n)}$, \eqref{eq:symbolic-formula} gives equality in the proposed lower bound. For this same ideal in characteristic two, H\`a, Nguyen and Nguyen~\cite[Conjectures~1.4 and~9.3, Remark~9.4]{HNN} conjectured that the sequence $\reg I^{(n)}/n$ does not converge. That question remains open.

The ideal $I$ is nonradical, since $xz\notin I$ and $(xz)^3\in I$. It is natural to consider the question: could a linear bound still hold for homogeneous prime ideals? For the degrees of the generators, Huneke~\cite[Problem~0.5]{Huneke} asked for the following specific linear bound.

\begin{question}[Huneke]\label{ques:huneke}
Let $P$ be a homogeneous prime ideal in a polynomial ring. Is $d(P^{(n)})\le n\,d(P)$ for all $n\ge1$?
\end{question}

For the corresponding question about radical ideals, H\`a and N.~V.~Trung~\cite[Problem~6.1 and Example~6.5]{HaNVTrung} constructed squarefree monomial ideals with $d(J^{(2)})-2d(J)$ arbitrarily large. A nonmonomial radical example of Hop D.~Nguyen appears in Asgharzadeh~\cite[Example~1.3]{Asghar}. For homogeneous prime ideals, our next result answers both Questions \ref{ques:HHT} and \ref{ques:huneke} negatively.

\begin{theorem}\label{main:prime}
Let $\kk$ be an arbitrary field. There exists a homogeneous prime ideal $P$ of height two in $\kk[X_0,X_1,X_2,u,v]$ such that
$$
 \reg P^{(n)}=\frac43n^2+O(n) \text{ and }
 d(P^{(n)})=\frac43n^2+O(n).
$$
The ideal $P$ remains a prime ideal after any field extension.
\end{theorem}

In particular, no constant depending on $P$ can take the place of $d(P)$ in Question~\ref{ques:huneke}. This also answers the linear bound part of Asgharzadeh's question~\cite[Problem~1.5]{Asghar}. Asgharzadeh~\cite[Proposition~5.2 and Remark~5.3]{Asghar} proved a polynomial bound on generator degrees for arbitrary homogeneous ideals.

The prime ideal $P$ comes from a pencil of plane cubics. The same construction with a different pencil can have quite different behavior. Theorem~\ref{tor:main} gives a criterion for quadratic growth in terms of the reducible members of the pencil.

\subsection{Niu's conjecture for ideal sheaves}
The ideal $P$ in Theorem~\ref{main:prime} defines a geometrically integral surface in $\mathbb P^4$. Over $\mathbb C$, this surface gives a counterexample to a conjecture of Niu~\cite[Conjecture~2.13]{Niu}. To recall its statement, let $\mathcal J$ be the ideal sheaf of a reduced projective subscheme and let $\mu:W\to\mathbb P^r$ be the blowup along $\mathcal J$. Write $\mathcal J\mathcal O_W=\mathcal O_W(-E)$ and let $H$ be the hyperplane class. The $s$-invariant $s(\mathcal J)$ is the infimum of the real numbers $t$ for which $t\mu^*H-E$ is nef. By Cutkosky, Ein and Lazarsfeld~\cite[Theorem~3.2]{CEL}, the asymptotic regularity of the ordinary sheaf powers is $\lim_{n\to\infty}\reg(\mathcal J^n)/n=s(\mathcal J)$. Niu~\cite[Conjecture~2.13]{Niu} proposed that $s(\mathcal J)$ also gives the coefficient of $n$ in a linear upper bound for the symbolic powers.

\begin{conjecture}[Niu]\label{conj:Niu}
Let $\mathcal J$ be the ideal sheaf of a reduced subscheme of $\mathbb P^r_{\mathbb C}$. There exists a constant $e$ such that $\reg\mathcal J^{(n)}\le n\,s(\mathcal J)+e$ for all $n\ge1$.
\end{conjecture}

Take $\mathcal J=\widetilde P$ over $\mathbb C$. Since $P^{(n)}$ is $P$-primary and $P$ is distinct from the irrelevant ideal, $P^{(n)}$ is saturated. Its sheafification is $\mathcal J^{(n)}$. Consequently,
$$
 \reg\mathcal J^{(n)}=\reg P^{(n)}=\frac43n^2+O(n).
$$
This disproves Conjecture~\ref{conj:Niu} even for the ideal sheaf of an integral surface. Niu~\cite[Theorem~2.8 and Corollaries~2.10--2.11]{Niu} proved his bound when ordinary and symbolic sheaf powers agree away from finitely many points. This includes reduced schemes that are local complete intersections away from finitely many points. For our surface, the local complete intersection condition fails along a line (Remark~\ref{tor:line}).

The asymptotic regularity in Question~\ref{ques:HHT} can exist and still exceed the $s$-invariant. This already occurs in the example of H\`a and N.~V.~Trung~\cite[Example~6.5]{HaNVTrung}. Attach two leaves to each vertex of a triangle and let $J$ be the cover ideal of this graph. Since $d(J)=4$, the sheaf $\widetilde J(4)$ is globally generated and $s(\widetilde J)\le4$. On the other hand, Dung, Hien, Nguyen and Trung~\cite[Theorem~5.15]{DHNT} give $\reg J^{(2q)}=9q$ and $\reg J^{(2q+1)}=9q+4$. The symbolic powers are saturated, so these formulas also compute the sheaf regularities. The asymptotic regularity therefore is $9/2$, although Niu's inequality fails for large $q$.

\subsection{Known linear bounds and limits}
In the case $\dim A/J\le2$ of Question~\ref{ques:HHT}, see Chandler~\cite[Corollary~7]{Chandler} and Herzog, Hoa and Trung~\cite[Corollary~2.4]{HHT} for a linear bound, and Chardin~\cite[Remark~6.12]{Chardin} for convergence via saturation. Our examples thus occur in the smallest possible quotient dimension. In quotient dimension three, a linear bound on $d(J^{(n)})$ already implies a linear bound on $\reg J^{(n)}$, by Herzog, Hoa and Trung~\cite[Corollary~2.7]{HHT}. The comparison of Herzog, Hoa and Trung~\cite[Proposition~2.2]{HHT} uses the same support condition as Niu~\cite[Theorem~2.8]{Niu}. In both arguments the ordinary and symbolic powers agree away from finitely many projective points. Chardin~\cite[Remark~6.12]{Chardin} obtains convergence when the scheme is a local complete intersection away from finitely many points. For fat points supported in the smooth locus of a weighted projective plane with pairwise coprime weights over an algebraically closed field, Cutkosky and Kurano~\cite[Theorem~4.6]{CK} show that $\reg J^{(n)}=\lfloor ns\rfloor+O(1)$, where $s$ is the $s$-invariant of the ideal sheaf. For reduced points in the ordinary projective plane this gives Niu's bound as well.

Herzog, Hoa and Trung~\cite[Corollary~2.5 and Theorem~2.9]{HHT} obtained a linear bound when the singular locus of $A/J$ has dimension at most one, and also when $J$ is monomial. For squarefree monomial ideals, Hoa and Trung~\cite[Theorems~4.7 and~4.9]{HT} proved that the asymptotic regularity exists. Monta\~no and N\'u\~nez-Betancourt~\cite[Theorem~3.5 and Corollary~3.6]{MN} gave a proof using splitting methods. Dung, Hien, Nguyen and Trung~\cite[Theorem~1.3]{DHNT} described the limit for an arbitrary monomial ideal in terms of a polyhedron and proved its rationality. Their examples also show that the regularity function need not be eventually linear, even for squarefree ideals of height two~\cite[Theorem~1.6]{DHNT}.

Determinantal ideals give another class of examples. Over $\mathbb C$, Raicu~\cite[Theorem~5.1]{Raicu} computed the regularity of sufficiently large symbolic powers of the ideals of nonmaximal minors of a generic matrix. The resulting functions are linear in the exponent. Perlman~\cite[Theorem~A]{Perlman} obtained analogous formulas for Pfaffian ideals. In positive characteristic, De Stefani, Monta\~no and N\'u\~nez-Betancourt~\cite[Theorems~B and~4.10]{DMN} established the existence of asymptotic regularity for $F$-split filtrations with Noetherian Rees algebra in standard graded polynomial rings over $F$-finite fields. Their applications include ideals of minors of generic, symmetric and Hankel matrices, as well as generic Pfaffian ideals.

Finite generation of the Rees algebra plays a central role in the linearity theorem for ordinary powers and its extension to modules $J^nM$ by Trung and Wang~\cite{TW}. For symbolic powers the Rees algebra need not be Noetherian. H\`a, Nguyen and Nguyen~\cite[Theorem~3.4]{HNN} considered more generally a graded family $(J_n)_{n\ge0}$ of nonzero homogeneous ideals in a polynomial ring. It was proved that $\reg J_n/n$ has a finite limit whenever the Rees algebra of the family is Noetherian. It follows that neither $I$ nor $P$ in our main theorems has a Noetherian symbolic Rees algebra. H\`a, Nguyen and Nguyen \cite[Theorem~4.1--4.2]{HNN} also obtained convergence without finite generation for families of $A_+$-primary ideals and, over an uncountable field, for families whose quotients are Cohen--Macaulay of the same dimension.

\subsection{Methods of proof}
In the example of H\`a, Nguyen and Nguyen~\cite{HNN}, both primary components of $I^{(n)}=Q^nS\cap(f,z)^n$ have regularity linear in $n$. To calculate the regularity of their intersection, consider the quotient by their sum. Its component of degree $n-\ell$ in $z$ is $C_{n,\ell}=R/(Q^n+(f^\ell))$ for $1\le\ell\le n$. Thus the quantity to compute is
$$
 \max_{1\le\ell\le n}\{\reg_R C_{n,\ell}+n-\ell\}.
$$
The maximum occurs at $\ell=n$. The quadratic term comes from a relation in just one degree in $x,y$, namely $3n+1$, the last nonzero degree modulo $Q^n$.

In this degree multiplication by $f^n$ gives a matrix $T(-n)^{n+2}\to T^n$, where $T=\kk[a,b]$. Interchanging $x$ and $y$ splits the matrix into two blocks, with $\lfloor n/2\rfloor$ and $\lceil n/2\rceil$ rows. A block with $r$ rows has $r+1$ columns. Its signed maximal minors give a relation, but the degree needed for regularity is the degree of the relation after division by their common factor. In Section~\ref{sec:top}, apolarity for binary forms shows that a common zero of the minors must lie on $b=0$. A binomial determinant, evaluated by the lattice path method of Gessel and Viennot~\cite{GV}, then shows that their greatest common divisor is $b^{\delta(n)}$, where $\delta(n)=\lfloor(n-1)^2/4\rfloor$. The resulting relation has degree $(r+1)n-\delta(n)$ in the shifted source. This accounts for both the quadratic term and the dependence on the parity of $n$.

What controls the remaining exponents $\ell<n$? If $v$ is one of the two relations just found, then $f^nv\in Q^n$. Differentiating this product $n-\ell$ times in $a,b$ keeps it in $Q^n$ and leaves a factor of $f^\ell$. After division by $f^\ell$, these derivatives span the kernel in degree $3n+1$ over $\kk(a,b)$. Their degrees give the required upper bound. Section~\ref{sec:symbolic} treats the lower degrees in $x,y$ and proves that $\reg_R C_{n,n}=3n+g(n)$ is the maximum above. One of the primitive relations also gives a minimal generator of $I^{(n)}$ of degree $3n+g(n)+2$.

For the prime ideal $P$, the degree of a minimal generator is forced by an intersection number. Section~\ref{sec:primeconstruction} starts with a plane quartic with a triple point and a pencil of cubics through the point. On the blowup $Z$ of the base points, let $C$ be the strict transform of the quartic, $H$ the pullback of a line and $F$ a fiber of the pencil. The bihomogeneous ideal of $C\subset Z\subset\mathbb P^2\times\mathbb P^1$ is $P$. An equation of $P^{(n)}$ of bidegree $(d,e)$ that restricts nontrivially to $Z$ leaves an effective divisor of class $dH+eF-nC$. When every member of the pencil is integral, the first such equation occurs in plane degree $d=3n+1$. Putting $L=3H-C$, the residual divisor $D$ then satisfies
$$
 D\sim nL+H+eF,\quad D\cdot F=3,\quad D^2=-8n^2-2n+1+6e.
$$
Adjunction gives $D^2\ge-(D\cdot F)^2=-9$, so $3e\ge4n^2+n-5$. For $e\gg0$, the restriction map onto the residual linear system is surjective, and that system has a section. Let $e_n$ be the least pencil degree for which an equation of plane degree $3n+1$ restricts nontrivially to $Z$. Such an equation is a minimal generator. Indeed, in smaller plane degree all equations vanish on $Z$, and in plane degree $3n+1$ the same holds for pencil degrees less than $e_n$.

The upper bound uses the same intersection calculation. For the pencil map $\pi:Z\to\mathbb P^1$, write $\pi_*\mathcal O_Z(nL+H)=\bigoplus_{i=1}^3\mathcal O(-e_i)$. Each summand yields an effective divisor of class $nL+H+e_iF$. Riemann--Roch and the lower bound give, respectively,
$$
 e_1+e_2+e_3=4n^2+n,\quad 3e_i\ge4n^2+n-5.
$$
Thus $e_i=(4n^2+n)/3+O(1)$ for each $i$. Section~\ref{sec:primeupper} extends the upper bound to higher plane degrees. In the other direction, fixing the pencil degree and comparing with a complete intersection gives a bound of $4n+2$ on the plane regularity. Since $u,v$ form a regular sequence on $P^{(n)}$, reduction modulo $u,v$ combines the two estimates and gives $\reg P^{(n)}\le4n^2/3+O(n)$. Section~\ref{sec:models} exhibits pencils satisfying the hypotheses over every prime field. A related use of the degree of a kernel bundle appears in the work of Trung and Truong~\cite[Theorem~8.3]{TTFrob} on Frobenius powers.

Section~\ref{sec:torsion} explains the role of the pencil. On its smooth generic cubic $E$, the line bundle $\mathcal O_E(L)$ has degree zero. If it has finite order $m$, a second equation in plane degree $3m$ gives a base point free pencil on the blowup of the generic plane. This leads to a linear bound for $\reg P^{(n)}$. If it has infinite order, the lower bound from the residual divisor persists, even in the presence of reducible fibers. Shioda's height pairing~\cite[Lemma~8.1 and Theorem~8.4]{Shioda} detects which case occurs from the components of those fibers.

\section{Maximal minors in the H\`a--Nguyen--Nguyen construction}\label{sec:top}

Let $\kk$ be a field of characteristic zero. Consider the ideal
$I=(x^3,y^3)S\cap(f,z)$ proposed by H\`a, Nguyen and Nguyen~\cite[Sections~9 and~12]{HNN},
where $S=\kk[a,b,x,y,z]$ and $f=axy-b(x^2+y^2)$.
Our aim in this section and the next is to compute $\reg_S I^{(n)}$ for all $n$.
Its growth will give a negative answer to the question of Herzog, Hoa and Trung~\cite[Question~2]{HHT}.
The calculation reduces to multiplication by $f^\ell$ modulo $(x^3,y^3)^n$, for $1\le\ell\le n$.
In the highest degree in $x,y$, the symmetry interchanging $x$ and $y$ splits the matrix of this map into two blocks.
When $\ell=n$, the maximal minors give a generator of the kernel of each block.
Differentiating the resulting relations gives the bound needed for smaller exponents.

\subsection{The presentation in top degree and its rank}
Fixing the degree in $x,y$ leaves a graded module over $T=\kk[a,b]$. The following notation will be used to compute the regularity of $C_{n,\ell}$ one such module at a time.

\begin{notation}\label{not:components}
Put $T=\kk[a,b]$, $R=T[x,y]$ and $Q=(x^3,y^3)\subset R$.
For $n\ge1$ and $1\le\ell\le n$, put
$A_n=\kk[x,y]/(x^3,y^3)^n$ and $C_{n,\ell}=R/(Q^n,f^\ell)$.
Give $R$ the bigrading $\deg x=\deg y=(1,0)$ and
$\deg a=\deg b=(0,1)$. For $t\in\mathbb Z$, set
$$
 M_{n,\ell,t}=(C_{n,\ell})_{(t,*)}
 =\bigoplus_{u\ge0}(C_{n,\ell})_{(t,u)},
$$
viewed as a graded $T$-module by the second degree $u$.
An element of degree $u$ in $M_{n,\ell,t}$ therefore has ordinary
degree $t+u$ in $C_{n,\ell}$. As usual, $(A_n)_d=0$ for $d<0$.
\end{notation}

A monomial $x^iy^j$ belongs to $Q^n$ precisely when $\lfloor i/3\rfloor+\lfloor j/3\rfloor\ge n$. Thus $(A_n)_t=\kk[x,y]_t$ for $0\le t<3n$, and $(A_n)_t=0$ for $t>3n+1$. Since $f$ has bidegree $(2,1)$, multiplication gives
\begin{equation}\label{eq:strand}
 T(-\ell)\otimes_\kk(A_n)_{t-2\ell}
 \xrightarrow{\ f^\ell\ }T\otimes_\kk(A_n)_t
 \longrightarrow M_{n,\ell,t}\longrightarrow0 .
\end{equation}
The variables $x,y$ act nilpotently on $C_{n,\ell}$. Localizing at either variable kills the module, so its \v Cech complex on $a,b,x,y$ reduces to the one on $a,b$. As a graded $T$-module, $C_{n,\ell}=\bigoplus_t M_{n,\ell,t}(-t)$. Hence
\begin{equation}\label{eq:strand-reg}
 \reg_R C_{n,\ell}=\max_{0\le t\le3n+1}\{t+\reg_T M_{n,\ell,t}\}.
\end{equation}
Section~\ref{sec:symbolic} bounds the terms with $t\le3n$ by a linear function of $n$. We turn to the term with $t=3n+1$.

A monomial of degree $3n+1$ survives modulo $Q^n$ precisely when both exponents are congruent to $2$ modulo $3$. Thus $(A_n)_{3n+1}$ has basis
\begin{equation}\label{eq:top-basis}
 w_i=x^{3i+2}y^{3n-1-3i},\text{ } 0\le i<n.
\end{equation}
For $\ell\ge1$, define
\begin{equation}\label{eq:coefficients}
 \left(au-b(u^2+1)\right)^\ell
 =\sum_{j=0}^{2\ell}c^{(\ell)}_j(a,b)u^j,
\end{equation}
and set $c^{(\ell)}_j=0$ outside this range. Each coefficient has
degree $\ell$ in $a,b$, and reciprocity gives
$c^{(\ell)}_j=c^{(\ell)}_{2\ell-j}$.
For $1\le\ell\le n$, put $E=3n+1-2\ell$.
Since $n+1\le E<3n$, the source of
\eqref{eq:strand} has basis $v_j=x^jy^{E-j}$, $0\le j\le E$.
The coefficient of $w_i$ in $f^\ell v_j$ is
$c^{(\ell)}_{3i+2-j}$. Thus $M_{n,\ell,3n+1}$ is the cokernel of
\begin{equation}\label{eq:top-matrix}
 \Phi_{n,\ell}=
 \left(c^{(\ell)}_{3i+2-j}\right)_{
     \substack{0\le i<n\\0\le j\le E}}
 :T(-\ell)^{E+1}\longrightarrow T^n.
\end{equation}

We first determine where $\Phi_{n,\ell}$ can drop rank. The exponents of $x$ in the basis \eqref{eq:top-basis} are all congruent to two modulo three. Under apolarity, this gives three differential equations for a functional vanishing on the image. The next lemma shows that these equations have no common nonzero solution in degree $3n+1$. Write $\End N=\sup\{d:N_d\ne0\}$, with $\End 0=-\infty$.

\begin{lemma}\label{lem:binary}
Let $\kk$ be a field of characteristic zero containing a primitive cube root of unity $\omega$.
For $\lambda\in\kk$, put
$$
 q_j(X,Y)=\lambda\omega^jXY-(\omega^{2j}X^2+Y^2),
 \text{ for }j=0,1,2.
$$
Then $\left(\kk[X,Y]/(q_0^n,q_1^n,q_2^n)\right)_{3n+1}=0$
for every $n\ge1$.
\end{lemma}
\begin{proof}
After extending the field, assume that $\kk$ is algebraically closed. Set
$B=\kk[X,Y]$ and $J=(q_0^n,q_1^n,q_2^n)$.
Suppose first that $\lambda\ne\pm1$. The quadrics are pairwise
coprime. Indeed, a common projective root of $q_0,q_1$ has
the form $(r:1)$ with $r\ne0$. Subtracting $\omega q_0(r,1)$
from $q_1(r,1)$ gives $r^2=\omega^2$, and substitution then
forces $\lambda=\pm1$. The other pairs follow by replacing
$X$ with $\omega X$.

The module of relations on $q_0^n,q_1^n,q_2^n$ is free of rank two, since it is a second syzygy over $B$. Thus there is a graded resolution
\begin{equation}\label{eq:hb-resolution}
 0\longrightarrow B(-\alpha)\oplus B(-\beta)
 \longrightarrow B(-2n)^3\longrightarrow B
 \longrightarrow B/J\longrightarrow0,
 \text{ with }\alpha\le\beta .
\end{equation}
This also covers the case of a redundant generator. Since $B/J$ has finite length, its Hilbert series
\begin{equation}\label{eq:hb-series}
 \operatorname{Hilb}_{B/J}(t)=
 \frac{1-3t^{2n}+t^\alpha+t^\beta}{(1-t)^2}
\end{equation}
gives $\alpha+\beta=6n$. Put $d=\alpha-2n\le n$. A relation of least degree has the form
\begin{equation}\label{eq:binary-syzygy}
 A_0q_0^n+A_1q_1^n+A_2q_2^n=0,\text{ with }A_j\in B_d.
\end{equation}
All three $A_j$ are nonzero. Indeed, a relation between only two of the powers would require a coefficient divisible by a form of degree $2n>d$.

To bound $d$, we use the homogeneous Mason--Stothers theorem~\cite[Theorem~4.2]{Nicklasson}, as in the syzygy gap estimates of Monsky~\cite{Monsky}. Set $G=\gcd(A_0q_0^n,A_1q_1^n,A_2q_2^n)$, $g=\deg G$, and $U_j=A_jq_j^n/G$. Since $U_0+U_1+U_2=0$, the $U_j$ are pairwise coprime. They have positive degree. Otherwise $A_0q_0^n$ and $A_1q_1^n$ would be proportional, forcing $q_0^n\mid A_1$. Also $G^2\mid A_0A_1A_2$, since a linear factor of $G$ divides at most one of the $q_j$. Outside the zeros of the $q_j$, every zero of $U_0U_1U_2$ is a zero of $A_0A_1A_2/G^2$. Consequently, counting distinct projective zeros by $\#V_{\mathbb P^1}$, the theorem gives
$$
 2n+d-g\le \#V_{\mathbb P^1}(U_0U_1U_2)-2
 \le 6+(3d-2g)-2 .
$$
It follows that $d\ge n-2$. Thus $\beta=4n-d\le3n+2$. Since $\beta\ge3n>2n$, the Hilbert series~\eqref{eq:hb-series} gives $\End(B/J)=\beta-2\le3n$, as required.

It remains to consider $\lambda=\varepsilon\in\{1,-1\}$.
Put $L_j=X+\varepsilon\omega^jY$. Direct multiplication gives
$$
 q_0=-L_1L_2,\text{ } q_1=-\omega^2L_0L_1,\text{ }
 q_2=-\omega L_0L_2.
$$
The three linear forms are distinct. The matrix
$$
 \begin{pmatrix}
 L_0^n&-L_2^n&0\\
 L_0^n&0&-L_1^n
 \end{pmatrix}
$$
has maximal minors generating $J$, up to nonzero scalars.
The Hilbert--Burch theorem~\cite[Chapter~20]{Eis} gives \eqref{eq:hb-resolution} with
$\alpha=\beta=3n$, so $\End(B/J)=3n-2$. This proves the
assertion in all cases.
\end{proof}

We apply the lemma to the dual of the map in \eqref{eq:top-matrix}. It suffices to treat $\ell=n$, since the image for a smaller exponent contains the image for $n$.

\begin{proposition}\label{prop:rank}
For $1\le\ell\le n$, the matrix $\Phi_{n,\ell}$ has rank $n$
at every projective point $(a:b)$ with $b\ne0$.
\end{proposition}
\begin{proof}
Extend the field to its algebraic closure and first take $\ell=n$.
After dividing by $b$, the specialized map is, up to
a nonzero scalar,
$$
 \kk[x,y]_{n+1}\xrightarrow{\ q^n\ }
 (A_n)_{3n+1},
 \text{ where }q=\lambda xy-x^2-y^2\text{ and }\lambda=a/b.
$$
Consider the perfect apolar pairing
$\langle h,F\rangle=h(\partial_U,\partial_V)F|_{U=V=0}$
between binary forms of the same degree. If the map were not
surjective, a nonzero functional annihilating its image would be
represented by a form
\begin{equation}\label{eq:apolar-support}
 F(U,V)=\sum_{i=0}^{n-1}\gamma_iU^{3i+2}V^{3n-1-3i}.
\end{equation}
Indeed, in characteristic zero the monomials in \eqref{eq:top-basis} are dual, up to nonzero scalars, to those occurring in $F$. Orthogonality to
$q^n\kk[x,y]_{n+1}$ is equivalent to
\begin{equation}\label{eq:apolar-annihilation}
 q(\partial_U,\partial_V)^nF=0.
\end{equation}

Let $CF(U,V)=F(\omega U,V)$ and $D=(\partial_U,\partial_V)$.
Then $CF=\omega^2F$ and $q(D)^nC^j=C^jq_j(D)^n$, where
the $q_j$ are as in Lemma~\ref{lem:binary}. Hence
$$
 0=\omega^{2j}q(D)^nF=q(D)^nC^jF=C^jq_j(D)^nF,
 \text{ }j=0,1,2.
$$
Since $C$ is invertible, $q_j(D)^nF=0$ for every $j$.
Thus $F$ is orthogonal to the component of $(q_0^n,q_1^n,q_2^n)$ in degree $3n+1$. By Lemma~\ref{lem:binary}, this is
the full space of binary forms of that degree. The perfect
pairing forces $F=0$, a contradiction.

For $\ell<n$, the image of multiplication by $f^n$ is contained
in that of multiplication by $f^\ell$, since
$f^nh=f^\ell(f^{n-\ell}h)$ and the second factor has the
required source degree. Surjectivity for $\ell=n$ therefore
implies the assertion for every $\ell\le n$.
\end{proof}

\subsection{The reflection blocks and their maximal minors}\label{sec:minors}

The rank statement controls the possible common factors of maximal
minors. To recover the degrees of relations from those factors, it
is useful to separate the presentation according to the reflection
$x\leftrightarrow y$. This produces two kernels of rank one when
$\ell=n$, each of which can be recovered from a cofactor vector.

The involution interchanging $x,y$ commutes with multiplication
by $f^\ell$. Since $2$ is invertible, its positive and negative
eigenspaces split \eqref{eq:top-matrix} into blocks
$\Phi^+_{n,\ell}$ and $\Phi^-_{n,\ell}$. These are constant
changes of basis, so they preserve the graded cokernel.
Reflection sends $w_i$ to $w_{n-1-i}$. Thus the numbers of rows in the two blocks are
\begin{equation}\label{eq:row-counts}
 r_+=\left\lceil\frac n2\right\rceil,
 \text{ } r_-=\left\lfloor\frac n2\right\rfloor.
\end{equation}
Choose target bases $w_i\pm w_{n-1-i}$, retaining the central
monomial in the positive block when $n$ is odd. On the source,
use $v_j\pm v_{E-j}$ and, when $E$ is even, the central monomial
$v_{E/2}$. Thus the column indices are
\begin{equation}\label{eq:column-indices}
 \begin{array}{ll}
 0\le j\le\lfloor E/2\rfloor&\text{in the positive block},\\
 0\le j\le\lfloor(E-1)/2\rfloor&\text{in the negative block}.
 \end{array}
\end{equation}
Each block has $n+1-\ell$ more columns than rows. In particular,
when $\ell=n$ both kernels have rank one over $\Frac(T)$.
In these bases the entries are
\begin{equation}\label{eq:reflection-entry}
 (\Phi^\pm_{n,\ell})_{ij}=
 \begin{cases}
 c^{(\ell)}_{3i+2-j}\pm c^{(\ell)}_{3i+2-(E-j)},&j<E/2,\\
 c^{(\ell)}_{3i+2-j},&j=E/2\text{ in the positive block}.
 \end{cases}
\end{equation}
For the central row in the positive block, the first line gives $2c^{(\ell)}_{3i+2-j}$ by reciprocity. The central column has the entry in the second line. Proposition~\ref{prop:rank} implies
that every nonempty block has full row rank at every point with
$b\ne0$.

The common power of $b$ will be measured by
\begin{equation}\label{eq:delta}
 \delta(\ell)=\left\lfloor\frac{(\ell-1)^2}{4}\right\rfloor.
\end{equation}
Its origin can be seen directly in the coefficients of $f^\ell$.
Write $\ord_b0=+\infty$. A term contributing to
$c^{(\ell)}_j$ selects $s$ factors $au$,
$v$ factors $-bu^2$, and $w$ factors $-b$, where
$s+v+w=\ell$ and $j=\ell+v-w$. Hence
\begin{equation}\label{eq:coefficient-order}
 \ord_b c^{(\ell)}_j\ge|j-\ell|.
\end{equation}
For $0\le j\le2\ell$, the term of this smallest order is unique
and equals
\begin{equation}\label{eq:coefficient-leading}
 (-1)^{|j-\ell|}\binom{\ell}{|j-\ell|}
 a^{\ell-|j-\ell|}b^{|j-\ell|}.
\end{equation}
Its coefficient is nonzero in characteristic zero.

In a maximal minor, the orders of entries add along a matching
of rows with columns. The following elementary observation gives
a lower bound that is independent of the selected columns. Applied
to the reflection blocks, it will force the same power of $b$ to
divide every maximal minor.

\begin{lemma}\label{lem:ordered}
Let $A_0<\cdots<A_{r-1}$ and
$0\le d_0<\cdots<d_{r-1}$ be integers. If the $(i,j)$th entry of a matrix
has $b$-order at least $|A_i-d_j|$, then its determinant has
$b$-order at least $\sum_{i=0}^{r-1}(i-A_i)_+$, where
$u_+=\max\{u,0\}$.
\end{lemma}
\begin{proof}
For $A\le A'$ and $d\le d'$, one has
$|A-d|+|A'-d'|\le|A-d'|+|A'-d|$.
Exchanging inverted pairs in any permutation $\sigma$ therefore
gives
$$
 \sum_i|A_i-d_{\sigma(i)}|
 \ge\sum_i|A_i-d_i|
 \ge\sum_i(d_i-A_i)_+
 \ge\sum_i(i-A_i)_+.
$$
Here the last inequality uses $d_i\ge i$. This bounds the order
of every term in the determinant expansion.
\end{proof}

We apply this estimate to both reflection blocks. It gives a power of $b$ dividing all their maximal minors. Its exponent depends only on $\ell$.

\begin{proposition}\label{prop:mixed-divisor}
Every maximal minor of either block $\Phi^\pm_{n,\ell}$ is
divisible by $b^{\delta(\ell)}$.
\end{proposition}
\begin{proof}
Let $q$ be the number of rows of the block and set
$A_i=3i+2-\ell$. Our representatives satisfy $A_i,j\le E/2$,
so $|A_i-(E-j)|\ge|A_i-j|$. By
\eqref{eq:coefficient-order}, each entry in
\eqref{eq:reflection-entry} has order at least $|A_i-j|$.
For any $q$ selected columns, Lemma~\ref{lem:ordered} now gives
the lower bound $\sum_{i=0}^{q-1}(\ell-2-2i)_+$.
Since $q\ge\lfloor n/2\rfloor\ge\lfloor\ell/2\rfloor$,
this sum includes every positive term in
\begin{equation}\label{eq:delta-sum}
 \sum_{i\ge0}(\ell-2-2i)_+
 =\begin{cases}h(h-1),&\ell=2h,\\h^2,&\ell=2h+1,\end{cases}
 =\delta(\ell).
\end{equation}
The only empty block occurs when $n=\ell=1$. Its empty maximal
minor is $1$, and $\delta(1)=0$, so the assertion holds there
as well.
\end{proof}

When $\ell=n$, Proposition~\ref{prop:rank} leaves $b$ as the only possible common factor of the maximal minors. To determine its multiplicity, we exhibit in each block a minor of order $\delta(n)$. Its coefficient at this order is a binomial determinant.

\begin{proposition}\label{prop:exact-gcd}
The greatest common divisor of the maximal minors of each block
$\Phi^\pm_{n,n}$ is $b^{\delta(n)}$, up to a nonzero constant.
\end{proposition}
\begin{proof}
After extending $\kk$ to its algebraic closure,
Proposition~\ref{prop:rank} shows that the common divisor can
vanish only at $b=0$. It is therefore a power of $b$.
Proposition~\ref{prop:mixed-divisor} gives the lower bound
$\delta(n)$ for its exponent. It remains to exhibit, in each
block, a maximal minor of exactly this order.

First consider either block for $n=2h$, or the negative block
for $n=2h+1$, with $h\ge1$. Select columns $j=0,\ldots,h-1$
and put $A_i=3i+2-n$ for $0\le i<h$. Here $E=n+1$, and
$|A_i-(E-j)|>|A_i-j|$ throughout the selected submatrix, so
reflected summands cannot contribute to its lowest possible
order. For every permutation $\sigma$,
\begin{equation}\label{eq:signed-distance-even}
 \sum_{i=0}^{h-1}(\sigma(i)-A_i)
 =\begin{cases}h(h-1),&n=2h,\\h^2,&n=2h+1,\end{cases}
 =\delta(n).
\end{equation}
If some $\sigma(i)<A_i$, replacing signed distances by absolute
distances increases the sum by at least two. Using
\eqref{eq:coefficient-leading}, the chosen minor $D$ thus satisfies
\begin{equation}\label{eq:pascal}
 \begin{split}
 D&\equiv(-1)^{\delta(n)}a^{hn-\delta(n)}b^{\delta(n)}P_n
                  \pmod{b^{\delta(n)+1}},\\
 P_n&=\det\left[\binom{n}{j-A_i}\right]_{0\le i,j<h},
 \end{split}
\end{equation}
where a binomial coefficient is zero outside its usual range.

The nonvanishing of $P_n$ follows from the lattice path interpretation
of binomial determinants of Gessel and Viennot~\cite{GV}. The entry
$\binom{n}{j-A_i}$ counts paths from $(0,A_i)$ to $(n,j)$ with
steps $(1,0)$ and $(1,1)$. Vertex-disjoint paths preserve the order of the endpoints, so $P_n$ counts families
joining $(0,A_i)$ to $(n,i)$ without common vertices.
Such a family is given explicitly by the heights
\begin{equation}\label{eq:paths}
 p_i(s)=\min\{i,A_i+s\},\text{ } 0\le s\le n.
\end{equation}
Indeed, $0\le i-A_i\le n$ gives
$$
 p_i(0)=A_i,\text{ }p_i(n)=i,\text{ }
 p_i(s+1)-p_i(s)\in\{0,1\},\text{ }p_i(s)<p_{i+1}(s).
$$
The last inequality follows from $i<i+1$ and $A_i<A_{i+1}$.
Thus $P_n\ge1$ as an integer and is nonzero in characteristic zero.
Equation~\eqref{eq:pascal} proves the
required exact order in these cases.

For the positive block with $n=2h+1$ and $h\ge1$, select
columns $d_0=0,\ldots,d_{h-1}=h-1,d_h=h+1$, and set
$A_i=3i+1-2h$ for $0\le i\le h$. The last row and column
are central, with $A_h=d_h=h+1$. For every permutation $\sigma$,
$$
 \sum_{i=0}^{h}(d_{\sigma(i)}-A_i)=h^2=\delta(n).
$$
If the central row is paired with $d_j=j<h$, the absolute
distance exceeds the signed distance by $2(h+1-j)\ge4$.
Such a term cannot contribute in order $h^2$. Therefore every
term of order $h^2$ pairs the central row with the central
column, whose entry is $c^{(n)}_n\equiv a^n\pmod b$.
Deleting them leaves a minor with the same leading coefficient
as in \eqref{eq:pascal}. Consequently
$$
 D_+\equiv(-1)^{h^2}a^{(h+1)n-h^2}b^{h^2}P_n
                         \pmod{b^{h^2+1}},
$$
and its order is exactly $h^2$.

Finally, for $n=1$, the negative block has empty minor $1$,
and the central entry of the positive block is $a$. Both have
order zero, as required.
\end{proof}

\subsection{Primitive relations and their derivatives}

The determinantal calculation now yields the degrees of the
relations. In a block with $r$ rows and $r+1$ columns, the cofactor
vector has degree $rn$. Dividing by the common factor found in
Proposition~\ref{prop:exact-gcd} gives the primitive generator of
its kernel over $T$. The following formulas include the shift $n$ in the source of the presentation.

\begin{corollary}\label{cor:kernel-shifts}
The two blocks of $\Phi_{n,n}$ have one-dimensional kernels over
$\Frac(T)$. The shifts of their polynomial kernel generators
in the presentation $T(-n)^{n+2}\to T^n$ are
\begin{equation}\label{eq:beta}
 (\beta_-,\beta_+)=
 \begin{cases}
 (h^2+3h,h^2+3h),&n=2h,\\
 (h^2+3h+1,h^2+5h+2),&n=2h+1.
 \end{cases}
\end{equation}
In particular, $\beta_{\max}=g(n)+1$.
\end{corollary}
\begin{proof}
Let $B=\Phi^\pm_{n,n}$ have $r$ rows and $r+1$ columns.
Its signed maximal minors form a nonzero kernel vector $u$,
whose nonzero coordinates have degree $rn$.
By Proposition~\ref{prop:exact-gcd}, the vector
$v=b^{-\delta(n)}u$ has relatively prime coordinates.
Every kernel vector is $(p/q)v$ for coprime $p,q\in T$.
If $(p/q)v\in T^{r+1}$, then $q\mid v_i$ for every $i$. Since the coordinates of $v$ are relatively prime, $q\in\kk^\times$. Hence $\ker B=Tv$.
Accounting for the shift in the source,
the degree of this generator in $T(-n)^{r+1}$ is
\begin{equation}\label{eq:cofactor-shift}
 \beta(r)=(r+1)n-\delta(n).
\end{equation}
Substituting \eqref{eq:row-counts} and \eqref{eq:delta-sum}
gives \eqref{eq:beta}. For $n=1$, the negative block is
$0\times1$, and the same calculation holds with empty minor $1$.
The last assertion follows from \eqref{eq:g}.
\end{proof}

For $\ell<n$ the kernels can have several generators. To bound their degrees, consider a matrix $\Phi$ with entries homogeneous of degree $e\ge1$. Let $Z$ be its kernel in the unshifted source $T^m$. This is a second syzygy over $T=\kk[a,b]$, so it is graded free. If vectors of degrees at most $D$ span $Z$ over $\Frac(T)$, every summand $T(-d)$ of $Z$ has $d\le D$. Otherwise all these vectors would project to zero on that summand. The resolution
$0\to Z(-e)\to T(-e)^m\to T^r\to M\to0$, where $M$ is the graded cokernel, gives
\begin{equation}\label{eq:kernel-bound}
 \reg_T M\le\max\{e-1,e+D-2\}.
\end{equation}
If $Z=0$, the bound is simply $e-1$.

We now use the two relations for $f^n$ to obtain relations for $f^\ell$. Differentiation in $a$ or $b$ preserves $Q^n$ and sends a multiple of $f^j$ to a multiple of $f^{j-1}$. Put $\gamma_n=\beta_+-n=g(n)+1-n$. This is the larger of the two coefficient degrees in Corollary~\ref{cor:kernel-shifts}.

\begin{proposition}\label{der:bound}
For $1\le\ell\le n$, the kernel of the top presentation \eqref{eq:top-matrix} is spanned over $\Frac(T)$ by polynomial vectors of coefficient degree at most $\gamma_n$. In particular,
$\reg_T M_{n,\ell,3n+1}\le\ell+\gamma_n-2$.
\end{proposition}
\begin{proof}
Put $N=3n+1$, $K=\Frac(T)$, and
$Z_j=\{v\in K[x,y]_{N-2j}:f^jv\in Q^n K[x,y]\}$.
To see that $Z_{n+1}=0$, specialize $(a,b)=(-2,1)$, so $f=-(x+y)^2$. By Harima, Migliore, Nagel and Watanabe~\cite[Proposition~4.4]{HMNW}, multiplication by every power of a general linear form on $A_n$ has maximal rank in every degree. Since $(x^3,y^3)^n$ is monomial, rescaling $x$ and $y$ shows that $x+y$ is such a form. The source $(A_n)_{n-1}$ and the target $(A_n)_N$ both have dimension $n$. Thus multiplication by $(x+y)^{2n+2}$ between them is an isomorphism. The determinant remains nonzero over $K$, proving the claim. The image of multiplication by $f^{n+1}$ is contained in that of $f^j$ for $1\le j\le n$. Hence $\dim_K Z_j=2(n+1-j)$.

Let $v_1,v_2$ be the primitive relations for $j=n$, written as forms in $x,y$. Their classes modulo $f$ are independent over $K$. Indeed, if $c_1v_1+c_2v_2=fw$ with $c_1,c_2\in K$, then $w\in Z_{n+1}=0$. Since $v_1,v_2$ are independent, $c_1=c_2=0$.

Set $h_j=f^n v_j$ for $j=1,2$ and $k=n-\ell$. The $2(k+1)$ forms $\partial_a^i h_j$, $0\le i\le k$, belong to $f^\ell Z_\ell$. To see that they are independent, observe that
$$
 \partial_a^i h_j\equiv (n)_i f^{n-i}(xy)^i v_j
                    \pmod{f^{n-i+1}},
$$
where $(n)_i=n(n-1)\cdots(n-i+1)$. In a relation over $K$, take the largest order $i$ that occurs. Divide by $f^{n-i}$ and reduce modulo $f$. Since $(n)_i\ne0$ and $\gcd(f,xy)=1$, independence of $v_1,v_2$ modulo $f$ forces both coefficients of order $i$ to vanish. The dimension count now gives a basis of $f^\ell Z_\ell$.

To control the coefficient degrees, use derivatives of order exactly $k$. For $m_j=\deg_{a,b}h_j$ the homogeneous Euler identity, applied to $\partial_a^i h_j$, gives
$$
 (m_j-i)_{k-i}\partial_a^i h_j
  =\sum_{r=0}^{k-i}\binom{k-i}{r}a^r b^{k-i-r}
       \partial_a^{i+r}\partial_b^{k-i-r}h_j .
$$
Here $m_j\ge n\ge k$, so $(m_j-i)_{k-i}\ne0$. Every mixed derivative on the right belongs to $Q^n$ and is divisible by $f^\ell$ in $T[x,y]$. After division, its coefficient degree is $m_j-k-\ell=m_j-n\le \gamma_n$. The resulting vectors span $Z_\ell$ over $K$. Now \eqref{eq:kernel-bound} gives the assertion since $\gamma_n\ge1$.
\end{proof}

\section{The regularity formula for the H\`a--Nguyen--Nguyen ideal}\label{sec:symbolic}

To prove Theorem~\ref{thm:symbolic-intro}, we return to the intersection $I^{(n)}=Q^nS\cap(f,z)^n$. The quotient by the sum of these two ideals decomposes according to the degree in $z$. As in the proof of \cite[Lemma~9.1(2)]{HNN}, its regularity is the largest of the shifted regularities $\reg_R C_{n,\ell}+n-\ell$. The first part of this section shows that $\ell=n$ attains this maximum. We then use a primitive relation from Section~\ref{sec:top} to produce a minimal generator of $I^{(n)}$ in the required degree.

\subsection{Comparing the regularities of the sums}
To compare the exponents $\ell$, we first bound the components $M_{n,\ell,t}$ below the top degree. For $t<3n$, the presentation in \eqref{eq:strand} is injective on the left. When $t=3n$, the part of $Q^n$ of polynomial degree $3n$ is spanned over $T$ by the monomials $x^{3i}y^{3(n-i)}$. Their invariance under $x\mapsto \omega x$, for a primitive cube root of unity $\omega$, will describe the kernel in this degree.

\begin{lemma}\label{lem:lower-strands}
For $0\le t<3n$, one has $\reg_T M_{n,\ell,t}\le\ell-1$.
Moreover,
\begin{equation}\label{eq:degree-three-n}
 \reg_T M_{n,\ell,3n}\le
 \begin{cases}
 \ell-1,&2\ell>n,\\
 3\ell-2,&2\ell\le n.
 \end{cases}
\end{equation}
\end{lemma}
\begin{proof}
For $t<3n$, both graded pieces of $A_n$ in \eqref{eq:strand} agree with those of $\kk[x,y]$. Thus the presenting map is injective and $\reg_T M_{n,\ell,t}\le\ell-1$.

For $t=3n$, extend $K=\Frac(T)$ by a primitive cube root of unity $\omega$. Put $f_j=f(\omega^jx,y)$, $G=f_1f_2$ and $H=fG$. The three quadrics are pairwise coprime by the calculation in the proof of Lemma~\ref{lem:binary} with $\lambda=a/b$, which is transcendental over $\kk$. The product $G$ lies in $T[x,y]$, since its coefficients are symmetric in $\omega,\omega^2$, and $H$ lies in $T[x^3,y^3]$ by invariance and homogeneity.

A relation over $K(\omega)$ is a form $v$ of degree $3n-2\ell$ with $f^\ell v=P(x^3,y^3)$ for some $P$ of degree $n$. Invariance gives $f_j^\ell\mid P(x^3,y^3)$ for all $j$, whence $H^\ell\mid P(x^3,y^3)$. If $2\ell>n$, then $6\ell>3n$, so $v=0$. Otherwise $P(x^3,y^3)/H^\ell$ belongs to $K(\omega)[x^3,y^3]$, again by invariance and homogeneity. Conversely every such quotient of the required degree gives a relation. A basis over $K(\omega)$ is therefore
$$
 G^\ell x^{3j}y^{3(n-2\ell-j)},\hspace{1em} 0\le j\le n-2\ell .
$$
These vectors are defined over $T$, so they also span the kernel over $K$. Each has coefficient degree $2\ell$. Formula~\eqref{eq:kernel-bound} with $e=\ell$ and $D=2\ell$ proves the assertion.
\end{proof}

The kernel degrees in Corollary~\ref{cor:kernel-shifts} give the exact regularity of $Q^n+(f^n)$ conjectured by H\`a, Nguyen and Nguyen~\cite[Conjecture~12.1]{HNN}. For $\ell<n$ we compare the regularities after the shift $n-\ell$, the degree in $z$ at which $C_{n,\ell}$ occurs.

\begin{theorem}\label{thm:sum}
For every $n\ge1$,
\begin{equation}\label{eq:sum-formula}
 \reg_R\left(Q^n+(f^n)\right)=3n+g(n)+1.
\end{equation}
Moreover,
\begin{equation}\label{eq:mixed-maximum}
 \max_{1\le\ell\le n}
 \left\{\reg_R\left(Q^n+(f^\ell)\right)+n-\ell\right\}
 =3n+g(n)+1.
\end{equation}
\end{theorem}

\begin{proof}
First suppose that $\ell=n$. Lemma~\ref{lem:lower-strands} gives
$$
 t+\reg_T M_{n,n,t}\le
 \begin{cases}
 4n-2,&t<3n,\\
 4n-1,&t=3n.
 \end{cases}
$$

In degree $3n+1$, the two reflection blocks have presentations
$T(-n)^{r_\pm+1}\to T^{r_\pm}$.  For $n\ge2$,
Corollary~\ref{cor:kernel-shifts} gives a single kernel generator in each
block, of degree $\beta_\pm$ in the shifted source. Since $n>0$ and
$\beta_\pm-n>0$, the resolutions
$$
 0\longrightarrow T(-\beta_\pm)\longrightarrow T(-n)^{r_\pm+1}
 \longrightarrow T^{r_\pm}\longrightarrow\coker\Phi^\pm_{n,n}
 \longrightarrow0
$$
are minimal. Hence
$$
 \reg_T M_{n,n,3n+1}
 =\max\{0,n-1,\beta_+-2,\beta_--2\}=g(n)-1.
$$
The last equality follows from \eqref{eq:beta}. When $n=1$, the
presentation is $\Phi_{1,1}=\begin{pmatrix}-b&a&-b\end{pmatrix}$,
so $M_{1,1,4}=T/(a,b)$ and the same formula holds.
Since $g(n)\ge n$, formula \eqref{eq:strand-reg} now gives
$\reg_R C_{n,n}=3n+g(n)$. Adding one proves
\eqref{eq:sum-formula}.

To compare all the exponents, it remains to prove
\begin{equation}\label{eq:weighted-quotient}
 \reg_R C_{n,\ell}+n-\ell\le3n+g(n)
 \text{ for }1\le\ell\le n.
\end{equation}
By Lemma~\ref{lem:lower-strands},
$$
 t+\reg_T M_{n,\ell,t}+n-\ell\le
 \begin{cases}
 4n-2,&t<3n,\\
 4n-1,&t=3n,\ 2\ell>n,\\
 4n+2\ell-2\le5n-2,&t=3n,\ 2\ell\le n.
 \end{cases}
$$
These bounds are at most $3n+g(n)$, since \eqref{eq:g} gives
$g(n)\ge\max\{n,2n-2\}$.

For $t=3n+1$, Proposition~\ref{der:bound} gives
$$
 3n+1+\reg_T M_{n,\ell,3n+1}+n-\ell
 \le 4n+\gamma_n-1=3n+g(n).
$$
This proves \eqref{eq:weighted-quotient}. Equality is attained at $\ell=n$ by \eqref{eq:sum-formula}.
\end{proof}

\subsection{Symbolic powers and their generators}
Write $P_0=(f,z)$. The polynomial $f$ is primitive over $\kk[x,y]$ and linear in $a,b$, so $P_0$ is a prime ideal of height two. The monomial ideal $Q^n$ is extended from an $(x,y)$-primary ideal in $\kk[x,y]$. Its only associated prime ideal in $R$ is $(x,y)$, so $Q^{(n)}=Q^n$. Thus H\`a, Nguyen and Nguyen~\cite[Lemma~9.1(1)]{HNN} give the primary decomposition
\begin{equation}\label{eq:symbolic-intersection}
 I^{(n)}=Q^nS\cap P_0^n .
\end{equation}
The two radicals are distinct prime ideals of height two. In particular, $I$ has no embedded prime ideals and all its symbolic powers are saturated.

The primitive relation in the positive reflection block also produces a minimal generator of $I^{(n)}$. To see this, we recover a generator of $Q^n:f^n$ in its least nonzero polynomial degree.

\begin{proposition}\label{cor:generator-degree}
For every $n\ge1$, the ideal $I^{(n)}$ has a minimal homogeneous generator of degree $3n+g(n)+2$.
\end{proposition}
\begin{proof}
Put $J_n=Q^n:f^n$. As in the proof of \cite[Lemma~9.2]{HNN}, $d<n$ implies $d+2n<3n$, so
$(J_n)_{(d,*)}=0$. The same vanishing for $d=n$ follows from the
injectivity at $t=3n$, $\ell=n$, in the proof of
Lemma~\ref{lem:lower-strands}. Since $n+1<3n$, the identification
of forms with their coefficient vectors gives
$$
 (J_n)_{(n+1,*)}
 \cong\ker\!\left(T^{n+2}\xrightarrow{\ \Phi_{n,n}\ }T^n\right).
$$
By Corollary~\ref{cor:kernel-shifts}, the primitive cofactor vector
of the positive block gives a homogeneous $T$-basis element $v$ of
$(J_n)_{(n+1,*)}$ of coefficient degree $\beta_+-n$.
Now $(R_+J_n)_{(n+1,*)}=(a,b)(J_n)_{(n+1,*)}$, so $v$ is a minimal
generator of $J_n$. Thus $f^nv$ is a minimal generator of
$f^nJ_n=Q^n\cap(f^n)$. It belongs to $I^{(n)}$, and evaluation at
$z=0$ maps $S_+I^{(n)}$ into $R_+(Q^n\cap(f^n))$. Hence $f^nv$
is minimal in $I^{(n)}$, of degree
$3n+(n+1)+(\beta_+-n)=3n+g(n)+2$.
\end{proof}

Theorem~\ref{thm:sum} determines the maximum in the regularity formula of \cite[Lemma~9.1(2)]{HNN}. The strict inequality required there holds for $n\ge2$. The case $n=1$ follows from the intersection sequence.

\begin{proof}[Proof of Theorem~\ref{thm:symbolic-intro}]
The resolution of $(x^3,y^3)^n$ gives $\reg_R Q^n=3n+2$. For $n\ge2$, $g(n)>1$, and hence
$\reg_R(Q^n+(f^n))=3n+g(n)+1>\max\{\reg_R Q^n,n\deg f\}$.
By \cite[Lemma~9.1(2)]{HNN} and~\eqref{eq:mixed-maximum},
$$
 \reg_S I^{(n)}
 =1+\max_{1\le\ell\le n}
   \{\reg_R(Q^n+(f^\ell))+n-\ell\}
 =3n+g(n)+2 .
$$
For $n=1$, $S/(QS+P_0)\simeq R/(Q+(f))$, with $z$ acting as zero. Thus $\reg_S(QS+P_0)=\reg_R(Q+(f))=5$ by~\eqref{eq:sum-formula}. The exact sequence
$0\to I\to QS\oplus P_0\to QS+P_0\to0$
gives $\reg_S I\le\max\{5,3,5+1\}=6$. The generator of degree six in \cite[Remark~12.3]{HNN} gives equality. Substituting~\eqref{eq:g} now gives the stated values of $\reg_S I^{(n)}$. By Proposition~\ref{cor:generator-degree}, $I^{(n)}$ has a minimal generator of this degree for every $n$. This gives the assertion about $d(I^{(n)})$.
\end{proof}

For $n=1,2,3$ the regularities are $6,11,18$. At $n=3$ the entries of each cofactor vector have a nonconstant common factor for the first time. Removing it exhibits the two distinct kernel degrees that occur for odd $n$.

\begin{example}\label{ex:third}
For $n=\ell=3$, the largest degree in $x,y$ is ten.  Formula
\eqref{eq:reflection-entry} gives
$$
 \begin{gathered}
 \Phi^-_{3,3}=\begin{pmatrix}-3b(a^2+b^2)&3ab^2\end{pmatrix},\\
 \Phi^+_{3,3}=\begin{pmatrix}
 -3b(a^2+b^2)&3ab^2&-b^3\\
 6ab^2&-6b(a^2+b^2)&a^3+6ab^2
 \end{pmatrix}.
 \end{gathered}
$$
The greatest common divisor of the maximal minors of each block
is $b$.  For the negative block this is immediate.  For the
positive block, every maximal minor is divisible by $b$, whereas
the determinant of columns one and three has lowest $b$-term
$-3a^5b$. Proposition~\ref{prop:rank} excludes any other common factor.
The primitive kernel generators therefore have coefficient
degrees $3-1=2$ and $6-1=5$, and shifts five and eight over $T$.
Thus $\reg_T M_{3,3,10}=6$.  Hence
$\reg_R(Q^3+(f^3))=17$ and $\reg_S I^{(3)}=18$.
The unequal shifts explain why the two reflection blocks must be
considered separately.
\end{example}

\section{A prime ideal from a pencil of plane cubics}\label{sec:primeconstruction}

The counterexample among prime ideals in Theorem~\ref{main:prime} comes from a plane quartic with a triple point and a pencil of cubics through that point. The strict transform of the quartic on the blowup of the nine base points of the pencil is a curve in $\mathbb P^2\times\mathbb P^1$. Its bihomogeneous ideal $P$, taken with the total grading, defines the surface in $\mathbb P^4$ of Theorem~\ref{main:prime}. The aim of this section is to find a minimal generator of $P^{(n)}$ whose degree grows quadratically with $n$. The lower bound comes from the self-intersection of a divisor on the blowup. Section~\ref{sec:primeupper} will give the matching upper bound.

We work first over an algebraically closed field $\kk$. Write $X_0,X_1,X_2$ for the coordinates on $\mathbb P^2$ and $u,v$ for the coordinates on the parameter line of the pencil. Set $A=\kk[X_0,X_1,X_2]$, $B=\kk[u,v]$ and $S=A\otimes_{\kk}B$. A form of bidegree $(d,e)$ has degree $d$ in the plane coordinates and degree $e$ in the pencil coordinates. The regularity of an ideal in $S$ is taken with respect to the total degree $d+e$.

Let $G$ define an integral plane quartic with an ordinary triple point at
$o=(0:0:1)$ and smooth strict transform on the blowup of $o$. Choose a
pencil of plane cubics with nine distinct transverse base points
$p_1=o,p_2,\ldots,p_9$. Assume that the generic member is smooth and $p_2,\ldots,p_9$ are disjoint from $V(G)$.
The independent linear terms at $o$ allow us to choose a basis $F_0,F_1$
of the pencil with
\begin{equation}\label{geo:pencil}
 F_0\equiv X_0X_2^2,\hspace{1em} F_1\equiv X_1X_2^2 \pmod{(X_0,X_1)^2}.
\end{equation}
Set $Y=\mathbb P^2\times\mathbb P^1$ and let $Z\subset Y$ be the zero
scheme of $\Psi=uF_0+vF_1$. Away from the base points, $Z$ is the graph of
$(F_1:-F_0)$. At each base point $F_0,F_1$ are regular parameters and the
same equation gives the blowup there. Thus $Z$ is the smooth surface
obtained by blowing up $p_1,\ldots,p_9$. Write $H$ for the pullback of a
line, $E_i$ for the exceptional curve over $p_i$, and $T=E_1$.
The second projection $p:Y\to\mathbb P^1$ restricts to a morphism
$\pi:Z\to\mathbb P^1$. Its fibers are the strict transforms of the pencil
members. Each member is smooth at the base points, so blowing up these points preserves each cubic as a curve, and each $E_i$ is a section.

Write $F$ for the class of a fiber and $C$ for the strict transform of
$V(G)$. The blowup formulas~\cite[Chapter~V, \S3]{Hartshorne} give
$F=3H-\sum_{i=1}^9E_i=-K_Z$ and $C\sim4H-3T$. In particular,
\begin{equation}\label{geo:intersections}
 H^2=1,\, T^2=-1,\, H\cdot T=F^2=0,\,
 H\cdot F=3,\, T\cdot F=1,\, C\cdot F=9.
\end{equation}
Since $C$ is an integral projective curve and $C\cdot F=9$, the restriction $\pi|_C:C\to\mathbb P^1$ is nonconstant and therefore finite of degree nine.
Restriction of $\mathcal O_Y(d,e)$ to $Z$ gives
$\mathcal O_Z(dH+eF)$. The divisor of $G$ on $Z$ is $C+3T$.

The multiplicity three along $T$ explains the colon in the following
description of the ideal of $C$.
\begin{proposition}\label{geo:prime}
Let $Q=(\Psi,G)\subset S$. Then $P=Q:X_0^3$ is the bihomogeneous prime
ideal of $C$. It has height two and $\dim S/P=3$.
\end{proposition}
\begin{proof}
The cubics $F_0,F_1$ are coprime, so $\Psi$ is a primitive linear form in
$u,v$ and is irreducible in $S$. Thus $Q$ is a complete intersection of
height two. On $Y$ it cuts out $C+3T$ on $Z$. An associated prime ideal of $Q$ supported on the irrelevant locus would contain either $(X_0,X_1,X_2)$ or $(u,v,G)$. Both ideals have height three, and $Q$ is unmixed of height two. Thus $Q$ has exactly two minimal prime ideals. They are the bihomogeneous ideal $P_C$ of the integral curve $C$ and the ideal $(X_0,X_1)$ of $T=\{o\}\times\mathbb P^1$. At $P_C$ the intersection is reduced,
so its primary component is $P_C$. Also $X_0\notin P_C$, since the quartic
is not contained in a line.

At $(X_0,X_1)$ the coefficient field is $\kk(X_2,u,v)$. By~\eqref{geo:pencil},
$S_{(X_0,X_1)}/(\Psi)$ is a discrete valuation ring with uniformizer $X_0$ and
$X_1\equiv-(u/v)X_0\pmod{X_0^2}$. If $g_3(X_0,X_1)$ is the nonzero cubic tangent
form of $G$ in the chart $X_2=1$, then $g_3(1,-u/v)\ne0$, since $u/v$ is
transcendental over $\kk$. Thus $G$ has order three in this ring and
$X_0^3\in Q S_{(X_0,X_1)}$. It follows that the $(X_0,X_1)$-primary component
contains $X_0^3$. Taking $Q:X_0^3$ leaves precisely $P_C$.
\end{proof}

Put $I_n=P^{(n)}$, $I_0=S$, and let $\mathcal I$ be the ideal sheaf of
$C$ in $Y$. Locally along $C$ its ideal is generated by a regular sequence $(\psi,h)$, where $\psi$ defines $Z$ and $h$ restricts to an equation of $C$ on $Z$. The quotients $\mathcal I^j/\mathcal I^{j+1}$ are symmetric powers of the conormal bundle~\cite[Tag~063M]{Stacks}. Since $C$ is integral, the filtration by powers of $\mathcal I$ shows that $\mathcal O_Y/\mathcal I^n$ has only the generic point of $C$ as an associated point. Above each affine chart of $Y$ the punctured affine cone is a product with $(\mathbb A^1\setminus\{0\})^2$, corresponding to the two inverted coordinates. Thus the only associated prime ideal of $P^n$ away from the irrelevant locus is $P$. Saturation by $(X_0,X_1,X_2)\cap(u,v)$ gives $I_n$. Hence, for $d,e\ge0$,
\begin{equation}\label{geo:saturation}
 (I_n)_{d,e}=H^0(Y,\mathcal I^n(d,e))
 \subseteq H^0(Y,\mathcal O_Y(d,e))=S_{d,e}.
\end{equation}

Put $L=3H-C=3T-H$. Then $L\cdot F=0$, $L^2=-8$ and $L\cdot H=-1$. The equations of the symbolic powers can be compared by restriction to $Z$. Indeed, reduction of $(\psi,h)^j$ modulo $\psi$ has image $(h^j)$ and kernel $\psi(\psi,h)^{j-1}$. For the kernel, use that $h$ is a nonzerodivisor modulo $\psi$. For $j\ge1$ and any integer $s$ this gives the exact sequence
\begin{equation}\label{geo:residual}
 0\longrightarrow\mathcal I^{j-1}(3(j-1)+s,-1)
 \xrightarrow{\ \Psi\ }\mathcal I^j(3j+s,0)
 \longrightarrow\mathcal O_Z(jL+sH)\longrightarrow0,
\end{equation}
where the last sheaf is viewed as a sheaf on $Y$.

If $g\in(I_n)_{d,e}$ is not divisible by $\Psi$, its nonzero restriction to $Z$ gives an effective divisor of class $dH+eF-nC$. Its intersection with the nef class $F$ is $3d-9n$. Thus for $d<3n$ every such $g$ is divisible by $\Psi$. Moreover, $F_0=\partial\Psi/\partial u$ does not belong to $P$, since a nonzero cubic cannot vanish on the integral quartic. It follows that $\Psi\notin P^2S_P$. The associated graded ring of $S_P$ is a polynomial ring over its residue field, so orders are additive under multiplication and $(I_n:\Psi)=I_{n-1}$. Dividing by $\Psi$ lowers the bidegree by $(3,1)$. Induction in $n$ now gives
\begin{equation}\label{geo:vanishing}
 (I_n)_{d,*}=0\quad\text{for }d<3n.
\end{equation}
This holds whether or not the pencil has reducible members.

For the rest of this section and for Section~\ref{sec:primeupper}, assume that every member of the pencil is integral. Then every effective divisor with fiber degree zero is a sum of fibers and has square zero. In particular, if $d=3n$, the class $nL+eF$ has fiber degree zero and square $-8n^2$. For $n\ge1$ it cannot be effective. The same division by $\Psi$ gives
\begin{equation}\label{geo:bottom}
 (I_n)_{3n,*}=\Psi^nB\simeq B(-n).
\end{equation}
For positive fiber degree, adjunction bounds the self-intersection of the residual divisor. This will give the required lower bound on its pencil degree.
\begin{lemma}\label{geo:square}
If $D$ is effective and $r=D\cdot F>0$, then $D^2\ge-r^2$.
\end{lemma}
\begin{proof}
Write the horizontal part of $D$ as $\sum_i m_i\Gamma_i$, and put
$e_i=\Gamma_i\cdot F\ge1$. By adjunction~\cite[Chapter~V, \S1]{Hartshorne},
$\Gamma_i^2=2p_a(\Gamma_i)-2+e_i\ge-1$. All vertical components have
square zero. Distinct curves have nonnegative intersection and
$\sum_i m_i e_i=r$, so
\begin{equation*}
 D^2\ge-\sum_i m_i^2\ge-\left(\sum_i m_i\right)^2\ge-r^2.\qedhere
\end{equation*}
\end{proof}

It remains to find an equation of plane degree $3n+1$ with nonzero restriction to $Z$. To lift such an equation we push forward~\eqref{geo:residual} to the parameter line. For $s\ge1$ and $j\ge0$ put
$$
 K_{j,s}=p_*\mathcal I^j(3j+s,0),\hspace{1em}
 V_{j,s}=\pi_*\mathcal O_Z(jL+sH).
$$
On each fiber of $\pi$ the latter line bundle has degree $3s$. An integral
plane cubic is Gorenstein with trivial dualizing sheaf, so Serre duality
and Riemann--Roch give $h^1=0$ and $h^0=3s$ for this line bundle on
every fiber. The morphism $\pi$ is flat, as $Z$ is integral and the base
is a smooth curve. Cohomology and base change~\cite[Chapter~III, Corollary~12.9 and Theorem~12.11]{Hartshorne}
therefore give a vector bundle $V_{j,s}$ of rank $3s$ and
$R^1\pi_*\mathcal O_Z(jL+sH)=0$.

As $R^1p_*\mathcal O_Y(s,0)=0$, induction in~\eqref{geo:residual} yields
$R^1p_*\mathcal I^j(3j+s,0)=0$ for every $j$. Pushing forward now gives
exact sequences of vector bundles on $\mathbb P^1$,
\begin{equation}\label{geo:bundle}
 0\longrightarrow K_{j-1,s}(-1)\longrightarrow K_{j,s}
 \longrightarrow V_{j,s}\longrightarrow0,\hspace{1em}
 K_{0,s}=\mathcal O_{\mathbb P^1}^{\binom{s+2}{2}}.
\end{equation}

We can now exhibit a minimal generator whose degree gives the required
quadratic lower bound. The choice of plane degree $3n+1$ keeps the fiber
degree of the residual divisor equal to three, independently of $n$.
\begin{proposition}\label{geo:lower}
For every $n\ge1$ there is a bihomogeneous minimal generator of $P^{(n)}$
of bidegree $(3n+1,e_n)$ with
$$
 e_n\ge\left\lceil\frac{4n^2+n-5}{3}\right\rceil.
$$
In particular $\reg_S P^{(n)}\ge d(P^{(n)})\ge 3n+1+\lceil(4n^2+n-5)/3\rceil$.
\end{proposition}
\begin{proof}
In~\eqref{geo:bundle} take $j=n$ and $s=1$. For $e\gg0$, the map
$H^0(K_{n,1}(e))\to H^0(V_{n,1}(e))$ is surjective and its target is
nonzero. By~\eqref{geo:saturation} and~\eqref{geo:residual}, some element
of $(I_n)_{3n+1,e}$ is therefore not divisible by $\Psi$. Take $e_n$ to
be the least such $e$ and choose one such element $g$. Restriction to $Z$
gives an effective divisor $D\sim nL+H+e_nF$ with
$$
 D\cdot F=3,\hspace{1em} D^2=-8n^2-2n+1+6e_n.
$$
Lemma~\ref{geo:square} gives $D^2\ge-9$, hence the bound on $e_n$.

Let $\mathfrak m=(X_0,X_1,X_2,u,v)$. Every element of
$(\mathfrak m I_n)_{3n+1,e_n}$ is divisible by $\Psi$. Indeed,
contributions from $X_0,X_1,X_2$ come from plane degree $3n$ and satisfy
\eqref{geo:bottom}, while those from $u,v$ come from pencil degree
$e_n-1$ and satisfy the defining minimality of $e_n$. Thus the class of
$g$ in $I_n/\mathfrak m I_n$ is nonzero. Its total degree is $3n+1+e_n$, giving the two inequalities.
\end{proof}

\section{An upper bound from the two gradings}\label{sec:primeupper}

Proposition~\ref{geo:lower} gives $\liminf_{n\to\infty}d(P^{(n)})/n^2\ge4/3$. To prove the matching upper bound for $\reg P^{(n)}$, we first fix the pencil degree and compare the plane degrees in $P^{(n)}$ with those in the complete intersection power $(\Psi,G)^n$. We then fix the plane degree. Here the splitting of $V_{j,s}$ on the parameter line bounds the pencil degrees. Reduction modulo the pencil coordinates $u,v$ combines these two estimates into a bound for total regularity.

Write $I_n=P^{(n)}$. At a fixed pencil degree $e$, the following lemma bounds the regularity in the plane coordinates independently of $e$. It applies to all the pencils of Section~\ref{sec:primeconstruction}, including those with reducible members.
\begin{lemma}\label{upp:horizontal}
For $n\ge1$ and $e\ge0$, one has $\reg_A(I_n)_{*,e}\le4n+2$.
\end{lemma}
\begin{proof}
Off $V(X_0,X_1)$ one has $P=Q$, by Proposition~\ref{geo:prime}. There $Q$ is locally either the unit ideal or a complete intersection prime ideal. Its powers in the latter case are primary. Thus $(I_n/Q^n)_{*,e}$, as an $A$-module, is supported on $V(X_0,X_1)$ and has dimension at most one.

Put $M=(I_n)_{*,e}\subset A^{e+1}$. Since $I_n$ is $P$-primary and $X_0\notin P$, multiplication by $X_0$ is injective on $A^{e+1}/M$. Consequently $H^0_{A_+}(M)=H^1_{A_+}(M)=0$. For $i\ge2$, the support estimate gives a surjection $H^i_{A_+}((Q^n)_{*,e})\to H^i_{A_+}(M)$. It suffices to bound the regularity of $(Q^n)_{*,e}$.

The generators $g_j=\Psi^jG^{n-j}$ of $Q^n$ have bidegrees $(4n-j,j)$ for $0\le j\le n$. The adjacent relations $\Psi g_j-Gg_{j+1}=0$ have bidegrees $(4n+3-j,j+1)$ for $0\le j<n$. They form a free basis of the relations, by the Hilbert--Burch theorem~\cite[Theorem~20.15]{Eis} applied to their bidiagonal matrix. Taking the components of pencil degree $e$ gives a free $A$-resolution. Its generator shifts are at most $4n$ and its first syzygy shifts are at most $4n+3$. Hence $\reg_A M\le4n+2$.
\end{proof}

By the splitting theorem on $\mathbb P^1$~\cite[Chapter~V, Exercise~2.6]{Hartshorne}, every vector bundle is a sum of line bundles. For $V=\bigoplus_i\mathcal O_{\mathbb P^1}(d_i)$,
write $\reg V=-\min_i d_i$. This is the least integer $e$ for which
$V(e)$ is generated by its global sections. We use the integers
$$
 r_j=\left\lceil\frac{4j^2+j+50}{3}\right\rceil
 \text{ for }j\ge0.
$$
For the next two lemmas assume all members of the pencil are integral. The estimate below is uniform in $s$. Only $s=1,2$ require a
numerical calculation.

\begin{lemma}\label{upp:bundles}
For $j,s\ge1$ one has $\reg V_{j,s}\le r_j$.
\end{lemma}
\begin{proof}
Set $D=jL+sH$. As in the proof of \eqref{geo:bundle},
$V_{j,s}$ has rank $3s$ and $R^1\pi_*\mathcal O_Z(D)=0$.
Riemann--Roch on the rational surface $Z$
and on $\mathbb P^1$~\cite[Chapter~V, \S1]{Hartshorne} gives
$$
 \deg V_{j,s}
 =\chi(\mathcal O_Z(D))-3s
 =1-4j^2-js+\frac{s^2-3s}{2}.
$$
Here $L^2=-8$, $L\cdot H=-1$, $L\cdot F=0$ and $K_Z=-F$.

Write $V_{j,s}=\bigoplus_{i=1}^{3s}\mathcal O(d_i)$. If
$H^0(V_{j,s}(e))\ne0$, the class $D+eF$ is effective. Since its
fiber degree is $3s$, Lemma~\ref{geo:square} gives
$$
 -8j^2-2js+s^2+6se=(D+eF)^2\ge-9s^2.
$$
Taking $e=-d_i$ gives $d_i\le-m_{j,s}$ for every $i$, where
$m_{j,s}=\lceil(4j^2+js-5s^2)/(3s)\rceil$. The sum of the $d_i$ is
known. Subtracting the upper bounds for all but the smallest summand
therefore yields
$$
 \reg V_{j,s}\le-\deg V_{j,s}-(3s-1)m_{j,s}
 \le \frac{4j^2}{3s}+\frac j3+\frac{9s^2}{2}-\frac{s}{6}-1.
$$
For $s=1$ and $s=2$ this gives, respectively,
$(4j^2+j+10)/3$ and $(2j^2+j+50)/3$.

It remains to pass from $s=2$ to all larger $s$. On a fiber $E$
take two linear forms in $X_0,X_1,X_2$ whose common zero lies off $E$.
Their evaluation sequence, tensored with $\mathcal O_E(jL+sH)$, is
$$
 0\to\mathcal O_E(jL+(s-1)H)
 \to\mathcal O_E(jL+sH)^{\oplus2}
 \to\mathcal O_E(jL+(s+1)H)\to0.
$$
For $s\ge2$ the line bundle on the left has positive degree, so the
map on sections is surjective. In particular multiplication by all
three coordinates is surjective on every fiber. Base change and
Nakayama's lemma now give $V_{j,s}^{\oplus3}\twoheadrightarrow V_{j,s+1}$.
A quotient of a globally generated bundle is globally generated.
Thus $\reg V_{j,s+1}\le\reg V_{j,s}$, as desired.
\end{proof}

The preceding splitting estimate controls the slices of the symbolic
power itself. The exact sequence for the residual divisor $C\subset Z$
accounts for the increase in degree from one symbolic power to the next.

\begin{lemma}\label{upp:vertical}
For $n\ge1$ and $d\ge0$ one has $\reg_B(I_n)_{d,*}\le r_n$.
\end{lemma}
\begin{proof}
For $d<3n$ the slice vanishes. For $d=3n$ it is $B(-n)$, by
\eqref{geo:bottom}. Suppose $d=3n+s$ with $s\ge1$.
Write $K_{n,s}=p_*(\mathcal I^n(3n+s,0))$, where $\mathcal I$ is
the ideal sheaf of $C$ in $Y$. The exact sequence \eqref{geo:bundle}
and Lemma~\ref{upp:bundles} give
$$
 \reg K_{n,s}\le \max\{1+\reg K_{n-1,s},\reg V_{n,s}\}.
$$
Indeed, for any bundle $W$ on $\mathbb P^1$, $\reg W\le q$ is
equivalent to $H^1(W(q-1))=0$. Since $K_{0,s}$ is trivial,
$r_n\ge r_{n-1}+1$, and $r_n\ge n$, induction gives
$\reg K_{n,s}\le r_n$.

The bundle $K_{n,s}$ injects into $p_*\mathcal O_Y(d,0)$, which is
trivial. Thus each summand has degree $-e_i$ with $e_i\ge0$.
Equation~\eqref{geo:saturation} and the projection formula identify
$(I_n)_{d,*}$ with $\bigoplus_{e\ge0}H^0(\mathbb P^1,K_{n,s}(e))$,
which is $\bigoplus_i B(-e_i)$ as a graded $B$-module.
Its regularity is $\max_i e_i=\reg K_{n,s}$.
\end{proof}

To pass from the two gradings to total regularity, observe that $u,v$ form an $I_n$-regular sequence for every pencil in our construction. Indeed $u\notin P$ since $C$ maps onto the parameter line. Thus $I_n:u=I_n$. If $vf\in uI_n$ for $f\in I_n$, coprimality gives $f=ug$ in $S$, and the colon equality gives $g\in I_n$. This proves the assertion. In particular, the Koszul complex on $u,v$ with coefficients in $I_n$ has zero higher homology in every plane degree, including $3n$.

The following comparison shows how few plane degrees one needs to examine in the second grading.

\begin{lemma}\label{upp:koszul}
Let $M$ be a finitely generated bigraded $S$-module concentrated in nonnegative plane degrees, and assume that $u,v$ form an $M$-regular sequence. Suppose $\reg_A M_{*,e}\le\lambda$ for every $e$, where $\lambda\ge0$. If $\reg_B M_{d,*}\le\mu$ for $0\le d\le\lambda$, then $\reg_S M\le\lambda+\mu$ in the total grading.
\end{lemma}
\begin{proof}
Set $N=M/(u,v)M$. Tensoring a minimal graded $S$-free resolution of $M$ with $S/(u,v)=A$ gives a minimal $A$-free resolution of $N$. Indeed the higher Tor modules vanish since $u,v$ form an $M$-regular sequence. Hence $\reg_S M=\reg_A N$ in the total grading.

In pencil degree $e$ the Koszul complex on $u,v$ gives an exact sequence of plane-graded $A$-modules
$$
 0\to M_{*,e-2}\to M_{*,e-1}^{\oplus2}\to M_{*,e}\to N_{*,e}\to0 .
$$
The regularity inequalities for exact sequences give $\reg_A N_{*,e}\le\lambda$. In particular, $N_{*,e}$ is generated in plane degrees $d\le\lambda$. For each such $d$, the pencil degrees of $N_{d,*}=M_{d,*}/(u,v)M_{d,*}$ are at most $\reg_B M_{d,*}\le\mu$. Therefore $N_{*,e}=0$ for $e>\mu$. In the total grading the summand $N_{*,e}$ is shifted by $e$, so $\reg_A N\le\lambda+\mu$.
\end{proof}

The estimate in each grading now gives an upper bound for the total regularity. Its quadratic term agrees with that of the lower bound in Proposition~\ref{geo:lower}.

\begin{theorem}\label{upp:asymptotic}
Let $P$ be the prime ideal of Section~\ref{sec:primeconstruction}. If all members of the pencil are integral, then for every $n\ge1$ one has
$$
 3n+1+\left\lceil\frac{4n^2+n-5}{3}\right\rceil
 \le d(P^{(n)})\le\reg_S P^{(n)}\le4n+r_n+2.
$$
In particular, $d(P^{(n)})=4n^2/3+O(n)$ and $\reg_S P^{(n)}=4n^2/3+O(n)$.
\end{theorem}
\begin{proof}
Proposition~\ref{geo:lower} gives the lower bound. Apply
Lemma~\ref{upp:koszul} to $I_n$ using Lemmas~\ref{upp:horizontal}
and~\ref{upp:vertical} for the upper bound. The two outer bounds have the same quadratic term.
\end{proof}

\section{Cubic pencils over the prime fields}\label{sec:models}

To complete the construction of Theorem~\ref{main:prime}, it remains to choose a quartic and a pencil that satisfy the geometric hypotheses over the ground field. A single quartic works in all characteristics. For the cubics we give two pencils with coefficients in $\{0,1,-1\}$. One works outside five characteristics and the other works in those five. We also give an example over $\mathbb Q$ for which the required resultants can be checked modulo $11$.

Throughout take $o=(0:0:1)$ and
\begin{equation}\label{mod:quartic}
 G=X_2X_0X_1(X_0+X_1)+X_0^4+X_0^3X_1+X_1^4.
\end{equation}
The two binary forms $X_0X_1(X_0+X_1)$ and $X_0^4+X_0^3X_1+X_1^4$ have no common zero on $\mathbb P^1$. Hence $G$, primitive and linear in $X_2$, is geometrically irreducible. Away from $o$, the derivative $G_{X_2}$ cannot vanish on $G=0$. At $o$ the tangent cone is $X_0X_1(X_0+X_1)$, with three distinct tangent directions, also in characteristic two. In the blowup chart $X_0=w$, $X_1=wt$, the equation of the strict transform is $t(1+t)+w(1+t+t^4)=0$. At either root of $t(1+t)$ the coefficient of $w$ is nonzero. The chart with $X_1=w$ treats the third direction. This proves smoothness of the strict transform.

Consider the cubics
\begin{equation}\label{mod:cubics}
 \begin{aligned}
 F_0&=X_0X_2^2+X_0^2X_2+X_1^3,\\
 F_1&=X_1X_2^2+c_0X_0^3+c_1X_0^2X_1+c_2X_0X_1^2+c_3X_1^3\\
    &\hspace{1em}{}+c_4X_0^2X_2+c_5X_0X_1X_2+c_6X_1^2X_2.
 \end{aligned}
\end{equation}
For the choices below, both the pencil and the resulting prime ideal are defined over the prime subfield of $\kk$.

\begin{theorem}\label{mod:primefields}
In $S=\kk[X_0,X_1,X_2,u,v]$, let $P=(uF_0+vF_1,G):X_0^3$, with $G,F_0,F_1$ given by \eqref{mod:quartic} and \eqref{mod:cubics}. For each of the following choices, $P$ is a geometrically prime ideal of height two. The bounds of Theorem~\ref{upp:asymptotic} hold.
\begin{enumerate}
\item $(c_0,\ldots,c_6)=(1,2,3,4,5,6,7)$ in characteristic zero.
\item $(c_0,\ldots,c_6)=(0,1,0,1,1,0,1)$ in characteristic zero and in every positive characteristic outside $\{3,11,23,241,3511\}$.
\item $(c_0,\ldots,c_6)=(1,0,-1,0,0,0,0)$ in each of the five remaining characteristics.
\end{enumerate}
In particular, this construction gives such a prime ideal over an arbitrary field.
\end{theorem}

\begin{proof}
Work first over an algebraic closure. At $o$ the linear terms of $F_0,F_1$ are $X_0,X_1$. The equality $F_0(0,X_1,X_2)=X_1^3$ excludes further base points on $X_0=0$. On $X_0=1$, put $t=X_1$ and introduce
\begin{align*}
 A(t)&=c_4+(c_5-1)t+c_6t^2, &B(t)&=c_0+c_1t+c_2t^2+c_3t^3-t^4,\\
 R(t)&=B^2-AB+t^3A^2, &D(t)&=A(1+t+t^4)-Bt(t+1).
\end{align*}
Then $F_0=X_2^2+X_2+t^3$ and $F_1-tF_0=AX_2+B$. If $A,B$ are coprime, the affine base scheme is given by $R(t)=0$, $X_2=-B(t)/A(t)$, with $A$ invertible there. The polynomial $R$ is monic of degree eight. Coprimality of $R,R'$ gives eight reduced points and hence transverse intersections. At these points $G=D/A$, so coprimality of $R,D$ excludes additional base points on the quartic.

It remains to rule out a line component of any pencil member. The restrictions of $F_0,F_1$ to $X_0=0$ are independent. On $X_1=tX_0$, dependence forces $A(t)=B(t)=0$, by comparing first the coefficients of $X_0X_2^2$ and then those of $X_0^2X_2,X_0^3$. The remaining lines have the form $X_2=\lambda X_0+tX_1$. Put $M=c_3+t^2+c_6t$. In descending powers of $X_0$, the coefficient vectors of the two restrictions are
\begin{align*}
 &(\lambda^2+\lambda,\ t(2\lambda+1),\ t^2,\ 1),\\
 &(c_0+c_4\lambda,\ c_1+\lambda^2+c_4t+c_5\lambda,\ c_2+2\lambda t+c_5t+c_6\lambda,\ M).
\end{align*}
Dependence forces the second vector to be $M$ times the first. Comparing the third coordinates gives $L\lambda=T$, where $L=2t+c_6$ and $T=Mt^2-c_2-c_5t$. Multiplying the first two coordinate equations by $L^2$ therefore gives
\begin{align*}
 U(t)&=c_0L^2+c_4TL-M(T^2+TL)=0,\\
 V(t)&=(c_1+c_4t-Mt)L^2+T^2+(c_5-2Mt)TL=0.
\end{align*}
No division by $L$ is needed, so this implication also holds at its roots. Thus $\gcd(U,V)=1$ excludes all remaining lines. Over an algebraically closed field every reducible or nonreduced cubic has a line component, so this verifies geometric integrality of every member.

The four resultants are given in the following table. For the first pencil it suffices to give their residues modulo $11$.
$$
\begin{array}{c|rrrr}
 &\operatorname{Res}(A,B)&\operatorname{Res}(R,R')&\operatorname{Res}(R,D)&\operatorname{Res}(U,V)\\ \hline
 (1)\pmod {11}&7&10&8&6\\
 (2)&3&-3823479&2169&1863\\
 (3)&1&-50965667&163&43319296
\end{array}
$$
A nonzero resultant after reduction excludes a common finite root, even if a leading coefficient vanishes in the residue field. The prime factors occurring in row (2) are $3,11,23,241,3511$, and the products of rows (2) and (3) are relatively prime. This proves all four coprimality assertions in the stated characteristics. All four resultants in row~(2) are odd, so the same tests apply in characteristic two.

Finally, the partial derivatives of $F_0$ are $X_2(X_2+2X_0),3X_1^2,X_0(2X_2+X_0)$. In characteristic different from three they have no common projective zero. In characteristic three take row (3), for which $F_1=X_1X_2^2+X_0^3-X_0X_1^2$. At a singular point $(F_1)_{X_0}=-X_1^2=0$ would give $X_1=0$, and then $F_1=0$ forces $X_0=0$. But $(F_1)_{X_1}(o)=1$. Thus in every case the pencil contains a smooth member, and smoothness holds on a nonempty open set of members. Proposition~\ref{geo:prime} and Theorem~\ref{upp:asymptotic} apply.

To return to the stated ground fields, note that colon by $X_0^3$ commutes with flat field extension, so the displayed ideal is geometrically prime. More generally, if $P$ is geometrically prime and $K/\kk$ is a field extension, the flat base change formula for associated prime ideals~\cite[Tag~0312]{Stacks} gives $\Ass_{S_K}(S_K/P^{(n)}S_K)=\{PS_K\}$, where $S_K=S\otimes_{\kk}K$. After localization at $PS_K$, the ideals $P^{(n)}S_K$ and $P^nS_K$ agree. Thus $P^{(n)}S_K=(PS_K)^{(n)}$. A minimal graded free resolution stays minimal after field extension. Thus both $d(P^{(n)})$ and $\reg P^{(n)}$ can be computed over the algebraic closure.
\end{proof}

The same construction gives families over infinite fields of arbitrary characteristic. In the space $\mathbb P^8$ of cubics through $o$, the locus of reducible cubics has dimension at most six. Indeed, a line through $o$ and an arbitrary conic depend on $1+5$ parameters, and a line and a conic through $o$ on $2+4$. Pencils form $\operatorname{Gr}(2,9)$ of dimension fourteen. The incidence of pencils meeting the reducible locus has dimension at most $6+7=13$. The incidence of pencils with another base point on $G$ has dimension at most $1+\dim\operatorname{Gr}(2,8)=13$ as well. Its image can be replaced by its closure, which is still proper in the Grassmannian. Transversality of the base scheme and smoothness of some member are open conditions, and the theorem gives a pencil satisfying both in every characteristic. Consider the affine chart of pencils with independent linear terms at $o$. Each such pencil has a unique basis of cubics with linear terms $X_0,X_1$. Its remaining fourteen coefficients are free parameters, seven for each cubic. A nonempty open subset of this affine chart therefore gives suitable pencils. An infinite field has rational points in every such open set.

For example, let $\mathcal M$ be the set of seven monomials of degree three in the ideal $(X_0,X_1)^2$. Over $\mathbb F_2(c_{i,m}:i=0,1,\;m\in\mathcal M)$, take $F_i=X_iX_2^2+\sum_{m\in\mathcal M}c_{i,m}m$ for $i=0,1$, with the fourteen coefficients algebraically independent. This pencil represents the generic point of the chart.

\section{Which cubic pencils give quadratic growth?}\label{sec:torsion}

The prime ideal in Theorem~\ref{main:prime} comes from a pencil whose members are all integral. We now allow reducible members and ask which pencils still give a counterexample to the linear bound of Herzog, Hoa and Trung~\cite{HHT}. Retain the quartic, the nine transverse base points and the smooth generic cubic $E$ of Section~\ref{sec:primeconstruction}. Over $K=\kk(\mathbb P^1)$, the exceptional section $T$ gives a $K$-point of $E$. The line bundle $\mathcal A=\mathcal O_E(3T-H)$ has degree zero. We show that $\reg P^{(n)}$ grows quadratically precisely when $\mathcal A$ has infinite order in $\operatorname{Pic}^0(E)$. When the class has finite order, the regularity satisfies the linear upper bound in Question~\ref{ques:HHT}.

Whether $\mathcal A$ has finite order can be decided by examining the reducible fibers. Work over an algebraically closed field of arbitrary characteristic. There are only finitely many singular fibers since the generic cubic is smooth. Let $N_1$ count the line--conic fibers in which $T$ meets the line and $N_2$ those in which it meets the conic. Let $N_3$ count the fibers that are unions of three lines. As before, $P$ denotes the bihomogeneous prime ideal of $C$, and $S$ carries the total grading.
\begin{theorem}\label{tor:main}
Put $\kappa=8-2N_1-N_2/2-2N_3$. Then $\kappa\ge0$, and $\kappa=0$ precisely when $\mathcal A$ is torsion. In that case $\reg P^{(n)}=O(n)$. If $\kappa>0$, both $d(P^{(n)})$ and $\reg P^{(n)}$ have quadratic growth. More precisely, for constants $c,C$ depending only on the pencil and the quartic,
$$
 \frac{\kappa}{6}n^2-cn\ \le\ d(P^{(n)})\ \le\ \reg P^{(n)}\ \le\ Cn^2 .
$$
\end{theorem}

If every member of the pencil is integral, the three counts vanish and $\kappa=8$. The lower bound in the theorem then has leading coefficient $4/3$, as in Theorem~\ref{upp:asymptotic}.

\subsection{The order of the line bundle on the generic cubic}
All fibers are reduced. Indeed, a repeated component of a cubic meets another member at a base point, where transversality makes every member smooth. Each reducible fiber therefore consists of a line and a conic or of three lines. The section $T$ meets exactly one component, at a smooth point. Let $W\subset\operatorname{Pic}(Z)\otimes\mathbb Q$ be spanned by the components disjoint from $T$. The intersection matrix for each fiber is $(-2)$ or $\left(\begin{smallmatrix}-2&1\\1&-2\end{smallmatrix}\right)$, by adjunction. Different fibers are orthogonal. Write $D^\circ=D-\operatorname{pr}_W(D)$ for the component of a divisor class $D$ perpendicular to $W$.

The first assertion below computes Shioda's height pairing~\cite[Lemma~8.1 and Theorem~8.4]{Shioda} for the particular class $3T-H$. The second is the estimate for effective divisors that we need in the presence of reducible fibers.
\begin{lemma}\label{tor:projection}
For $L=3T-H$, one has $-(L^\circ)^2=\kappa$, and this number vanishes if and only if $\mathcal O_E(L)$ is torsion. If $D$ is effective and $D\cdot F=r>0$, then $(D^\circ)^2\ge-r^2$.
\end{lemma}
\begin{proof}
The class $L^\circ+3F$ is orthogonal to $F$, $T$ and $W$, and restricts to $\mathcal A$ on $E$. Indeed, $L\cdot T=-3$, $L\cdot F=0$, and $T$ is disjoint from the components spanning $W$. This is the orthogonal representative of $\mathcal A$ in Shioda's construction~\cite[Lemma~8.1]{Shioda}. By~\cite[Theorem~8.4]{Shioda}, its negative square is the height of $\mathcal A$, which vanishes precisely for a torsion class.

Since $L^\circ\cdot F=0$, the representative has square $(L^\circ)^2$. For a component $\Gamma$ disjoint from $T$, one has $L\cdot\Gamma=-H\cdot\Gamma$. When $T$ meets the line in a line--conic fiber, $L$ meets the remaining component in degree $-2$ and the projection has square $-2$. When $T$ meets the conic, the corresponding degree is $-1$ and the square is $-1/2$. For a three-line fiber the projection is the sum of the two lines disjoint from $T$, of square $-2$. Subtracting the squares of these projections from $L^2=-8$ gives $-(L^\circ)^2=\kappa$.

Write $D=D_h+D_v$ for the horizontal and vertical parts. If $D_h=\sum m_i\Gamma_i$, then $\sum m_i\le r$ and $\Gamma_i^2\ge-1$ by adjunction, so $D_h^2\ge-r^2$. Projection sends each full fiber to $F$, each component in $W$ to zero under $D\mapsto D^\circ$, and the component meeting $T$ to $F$. Hence $D_v^\circ=cF$ for some $c\ge0$. It follows that
$(D^\circ)^2=D_h^2-(\operatorname{pr}_W D_h)^2+2cr\ge-r^2$.
\end{proof}

The intersection calculation determines whether $\mathcal A$ is torsion. We next relate its order to the equations of $P^{(n)}$ in plane degree $3n$.
Let $D=C_K\subset E$. This is a Cartier divisor of degree nine and a local complete intersection in $\mathbb P^2_K$. These facts hold even if $D$ becomes nonreduced after a field extension. Write $\mathcal J$ for its ideal in $\mathbb P^2_K$. Taking $s=0$ in the residual sequence~\eqref{geo:residual} and restricting to the generic fiber give
\begin{equation}\label{tor:generic}
 0\longrightarrow\mathcal J^{n-1}(3n-3)
 \xrightarrow{\ \Psi_K\ }\mathcal J^n(3n)
 \longrightarrow\mathcal A^n\longrightarrow0.
\end{equation}
The length of $\mathcal O/\mathcal J^n$ is $9\binom{n+1}{2}$ because $\mathcal J^i/\mathcal J^{i+1}$ has rank $i+1$ over $\mathcal O_D$. Thus $\chi(\mathcal J^n(3n))=1$ and $H^2(\mathcal J^n(3n))=0$.

By~\eqref{geo:vanishing} we need only consider plane degrees $d\ge3n$. In degree $3n$ the residual bundle has degree zero. The lifting argument below is the one underlying the classical criterion for a Halphen pencil, as in Cantat and Dolgachev~\cite[Proposition~2.2]{CantatDolgachev} for a smooth rational surface. Here it is applied to the divisor $D$ over $K$, which need not consist of nine distinct geometric points.
\begin{lemma}\label{tor:first}
If $\mathcal A$ has infinite order, then $(I_n)_{3n,*}=B\Psi^n$. If $\mathcal A$ has order $m$, there is a section $g_K\in H^0(\mathbb P^2_K,\mathcal J^m(3m))$ whose residual restriction trivializes $\mathcal A^m$.
\end{lemma}
\begin{proof}
A degree-zero line bundle on $E$ has a nonzero section precisely when it is trivial. If $\mathcal A^j$ is nontrivial for $1\le j\le n$, induction in \eqref{tor:generic} gives $H^0(\mathcal J^n(3n))=K\Psi_K^n$. A global equation of plane degree $3n$ is then a multiple of $\Psi^n$ over $\kk(u,v)$. As a polynomial in the plane coordinates $\Psi$ is primitive over $B$: a common divisor of its coefficients would make $uF_0+vF_1$ identically zero at a point of the parameter line. Gauss's lemma therefore gives a multiple over $B$. In the infinite order case the reverse inclusion follows from $\Psi\in P$.

Suppose that $\mathcal A$ has order $m$. The same induction gives $h^0(\mathcal J^{m-1}(3m-3))=1$, including $m=1$. Its Euler characteristic is one and $h^2=0$, so its $H^1$ vanishes. Sequence~\eqref{tor:generic} at $n=m$ now lifts a generator of $H^0(E,\mathcal A^m)$.
\end{proof}

\subsection{Linear and quadratic bounds for the pencil degrees}
Put $K_{j,s}=p_*\mathcal I^j(3j+s,0)$ and $V_{j,s}=\pi_*\mathcal O_Z(jL+sH)$ as in Section~\ref{sec:primeconstruction}. These are torsion-free sheaves on the smooth parameter line, hence vector bundles. The inclusion $\mathcal I^j\subseteq\mathcal O_Y$ embeds $K_{j,s}$ in the trivial bundle $p_*\mathcal O_Y(3j+s,0)$. Thus all its splitting degrees are nonpositive. For a nonzero slice, the projection formula and~\eqref{geo:saturation} give $(I_j)_{3j+s,*}=\bigoplus_{e\ge0} H^0(K_{j,s}(e))$. A summand $\mathcal O(-q)$ of $K_{j,s}$ contributes $B(-q)$ since $q\ge0$. Thus $\reg_B(I_j)_{3j+s,*}=\reg K_{j,s}$, also when $s=0$.

To bound this regularity, it suffices to produce sections which span the generic fiber. Indeed, suppose $\bigoplus_i\mathcal O(-\eta_i)\to V$ is an injection of full rank, and put $q=\max_i\eta_i$. Then global sections span the generic fiber of $V(q)$. Every summand of $V(q)$ has nonnegative degree, so $\reg V\le q$.

When $\mathcal A$ is torsion, finitely many equations on the generic plane suffice for all the slices.
\begin{proposition}\label{tor:linear}
If $\mathcal A$ is torsion, then $\reg P^{(n)}=O(n)$.
\end{proposition}
\begin{proof}
Let $\sigma:X_D\to\mathbb P^2_K$ be the blowup of $\mathcal J$, let $H'$ be the pullback of a line, and let $E'$ be the strict transform of $E$. The curve $E'$ is isomorphic to $E$ since $D$ is Cartier on $E$. Locally $\mathcal J=(\psi,h)$ is a regular sequence, with $\psi$ defining $E$. On the blowup chart corresponding to $h$, the transform is defined by $\psi/h$. Thus $\mathcal O(E')=\mathcal O(3H')\otimes\mathcal J\mathcal O_{X_D}$ and $\mathcal O_{E'}(E')=\mathcal A$. Also $\sigma_*((\mathcal J\mathcal O_{X_D})^n)=\mathcal J^n$ for $n\ge0$. Indeed the local blowup is the hypersurface $hU-\psi V=0$ in $\mathbb P^1_{\mathcal O}$, and its hypersurface sequence in degree $n$ has $H^1(\mathcal O(n-1))=0$.

For $m$ as in Lemma~\ref{tor:first}, the sections $\Psi_K^m$ and $g_K$ of $\mathcal O(mE')$ have no common zero. The divisor of the first is $mE'$ and the restriction of the second trivializes the line bundle on $E'$. Thus $E'$ is semiample. So is $H'$, and the multisection algebra
$$
 \bigoplus_{n,s\ge0}H^0(X_D,\mathcal O(nE'+sH'))
 =\bigoplus_{n,s\ge0}H^0(\mathbb P^2_K,\mathcal J^n(3n+s))
$$
is finitely generated over $K$. This is the finite generation property of semiample line bundles, stated over an algebraically closed field of characteristic zero in~\cite[Proposition~1.1]{HassettTschinkel}. To apply it here, write the algebra as the section ring of the tautological line bundle $B'$ on the projective bundle of $\mathcal O(E')\oplus\mathcal O(H')$. A common globally generated power of the two summands makes $B'^q$ globally generated for some $q>0$. Let $g$ be the morphism to projective space defined by these sections. By the projection formula, the terms in each degree class $i$ modulo $q$ form the graded module of sections of the nonnegative twists of $g_*(B'^i)$, for $0\le i<q$. This module is finite over the polynomial coordinate ring by Serre's theorem for coherent sheaves on projective space.

Choose homogeneous algebra generators of bidegrees $(n_i,s_i)\ne(0,0)$. After clearing denominators on the parameter line, lift them to sections of $K_{n_i,s_i}(\eta_i)$, where $0\le \eta_i\le c(n_i+s_i)$ for a fixed $c$. In bidegree $(n,s)$ basis monomials over $K$ now lift to sections of pencil degrees at most $c(n+s)$. The full-rank observation gives $\reg K_{n,s}\le c(n+s)$. By Lemmas~\ref{upp:horizontal} and~\ref{upp:koszul} we need only plane degrees $d\le4n+2$. By~\eqref{geo:vanishing}, this leaves $d=3n+s$ with $0\le s\le n+2$, so $\reg I_n=O(n)$.
\end{proof}

For a nontorsion class it suffices to bound these same pencil degrees quadratically. The additional term in the estimate below measures the failure of the residual sequence to stay exact after pushforward at a reducible fiber.
\begin{lemma}\label{tor:quadratic}
For each fixed $c>0$, $\reg K_{n,s}=O_c(n^2)$ for $1\le s\le cn$.
\end{lemma}
\begin{proof}
Let $\Delta$ be the reduced divisor of reducible members of the pencil. For $j,s\ge1$, multiplication by the defining section of $j\Delta$ kills $R^1\pi_*\mathcal O_Z(jL+sH)$. To verify this, let $\Gamma$ be the component meeting $T$ in each reducible fiber. Add to $jL+sH$ the divisor $j\Gamma$ when $\Gamma$ is a line and $\lceil j/2\rceil\Gamma$ when $\Gamma$ is a conic. On a line--conic fiber the resulting degrees on the line and conic are $(s,2s)$ when $T$ meets the line, and $(s+\epsilon,2s-\epsilon)$ when $T$ meets the conic, with $\epsilon=2\lceil j/2\rceil-j$. On a three-line fiber each degree is $s$. These computations use intersection multiplicities, so allow tangency or concurrence.

The correction $W_j$ summed over the fibers satisfies $0\le W_j\le j\pi^*\Delta$. The corrected bundle has positive degree on every component of every fiber. Its inverse therefore has no sections on any fiber, including a reducible one. Each fiber is a plane cubic of arithmetic genus one with trivial dualizing sheaf. Fiberwise duality and cohomology and base change now give $R^1\pi_*\mathcal O_Z(jL+sH+W_j)=0$. The map to the higher direct image after twisting by $j\pi^*\Delta$ factors through this zero sheaf, proving the claim.

Put $U_{j,s}=R^1p_*\mathcal I^j(3j+s,0)$. In~\eqref{geo:residual} the second higher direct image of the left term vanishes. Indeed $C\to\mathbb P^1$ is finite, as are its thickenings, and $R^2p_*\mathcal O_Y(3(j-1)+s,0)=0$. The long exact sequence gives $U_{j-1,s}(-1)\to U_{j,s}\to R^1\pi_*\mathcal O_Z(jL+sH)$. The last sheaf is killed by the ideal of $j\Delta$, so that ideal sends $U_{j,s}$ into the image of $U_{j-1,s}(-1)$. Induction from $U_{0,s}=0$ shows that the ideal of $\tau_j\Delta$ kills $U_{j,s}$, where $\tau_j=1+\cdots+j$. For $J_{j,s}=\operatorname{im}(K_{j,s}\to V_{j,s})$ this gives
$$
 V_{j,s}(-\tau_{j-1}\Delta)\subseteq J_{j,s}\subseteq V_{j,s},
 \hspace{1em}
 0\to K_{j-1,s}(-1)\to K_{j,s}\to J_{j,s}\to0 .
$$
The first inclusion has full rank, so the observation at the start of the subsection bounds $\reg J_{j,s}$ by $\reg V_{j,s}+\tau_{j-1}\deg\Delta$. The exact sequence then gives
$$
 \reg K_{j,s}\le\max\{1+\reg K_{j-1,s},\ \reg V_{j,s}+\tau_{j-1}\deg\Delta\}.
$$

Finally $\reg V_{j,s}\le1+h^1(\mathbb P^1,V_{j,s})\le1+h^1(Z,\mathcal O_Z(jL+sH))$ by splitting on $\mathbb P^1$ and Leray. The last dimension is $O((j+s+1)^2)$. Indeed choose a very ample $D_0$ so that $D_0\pm L$ and $D_0\pm H$ are effective. Comparing sections with those of $(j+s)D_0$ and $K_Z+(j+s)D_0$ bounds $h^0$ and $h^2$ quadratically. Surface Riemann--Roch gives the bound for $h^1$. Iterating the inequality from the trivial bundle $K_{0,s}$ gives $\reg K_{n,s}\le n+\max_{1\le j\le n}\max\{0,\reg V_{j,s}+\tau_{j-1}\deg\Delta\}$. For $s\le cn$, the maximum is $O_c(n^2)$.
\end{proof}

It remains to find a generator of quadratic degree when $\kappa>0$. The projection of Lemma~\ref{tor:projection} removes precisely the terms in the self-intersection that can come from reducible fibers.
\begin{proof}[Proof of Theorem~\ref{tor:main}]
Lemma~\ref{tor:projection} and Proposition~\ref{tor:linear} settle the torsion case. For $\kappa>0$, Lemma~\ref{tor:first} gives $\reg_B(I_n)_{3n,*}=n$. Lemmas~\ref{upp:horizontal}, \ref{upp:koszul} and~\ref{tor:quadratic} give $\reg I_n=O(n^2)$, since by~\eqref{geo:vanishing} only $1\le s\le n+2$ remain.

For $s=1$ the image $J_{n,1}$ in the preceding proof has the same generic rank as $V_{n,1}$, namely three by Riemann--Roch on $E$. For $e\gg0$ it has a nonzero section after twisting by $e$, and this section lifts to $K_{n,1}(e)$ by the short exact sequence above. Choose the least $e_n$ for which such an equation has nonzero restriction to $Z$. Its residual divisor has class $nL+H+e_nF$ and fiber degree three. Lemma~\ref{tor:projection} gives
$$
 -9\le -\kappa n^2+2nL^\circ\cdot H^\circ+(H^\circ)^2+6e_n.
$$
All equations of plane degree at most $3n$ are divisible by $\Psi$ by~\eqref{geo:vanishing} and Lemma~\ref{tor:first}, as are those of bidegree $(3n+1,e)$ for $e<e_n$. Thus the chosen equation survives modulo $S_+I_n$. Its total degree is $3n+1+e_n$, proving the asserted lower bound.
\end{proof}

Over $\mathbb C$, if $\mathcal A$ has infinite order, Theorem~\ref{tor:main} also gives a counterexample to Niu's conjecture~\cite[Conjecture~2.13]{Niu}. Indeed the symbolic powers of $P$ are saturated, so their regularities agree with those of the corresponding ideal sheaves. The following observation locates the failure of the hypothesis in Niu's positive result~\cite[Corollary~2.10]{Niu}.
\begin{remark}\label{tor:line}
When $\mathcal A$ has infinite order, $X=\operatorname{Proj}(S/P)$ fails to be a local complete intersection along the line $\Lambda=V(X_0,X_1,X_2)\subset\mathbb P^4$. Indeed $P$ has no elements of plane degree less than three, so $\Lambda\subset X$. On $u\ne0$, take $v/u$ as parameter and dehomogenize the plane variables by $u$. At the generic point of $\Lambda$ the local ambient ring is $K[X_0,X_1,X_2]_{(X_0,X_1,X_2)}$. There $P$ is the localization of the homogeneous ideal of $D\subset\mathbb P^2_K$, since taking the generic fiber of the bihomogeneous ideal inverts the nonzero polynomials in the parameter. It has exactly one independent cubic and no forms of smaller degree by \eqref{tor:generic}. If it were a complete intersection, graded Nakayama would give two homogeneous generators, of degrees $3$ and at least $4$. Their intersection would have length at least $12$, whereas $D$ has length $9$. Since the local complete intersection locus is open, its complement contains all of $\Lambda$.
\end{remark}

The examples in this paper have quotient dimension three. In our second paper [14, Theorems 1.1–1.3], we show that in this dimension the optimal exponent is $r-2$ for every $r\ge5$, where $r$ is the number of variables. Unmixed ideals over $\mathbb C$ attain this bound. In five variables, cubic growth is already attained by a reduced surface over $\mathbb C$ and by an integral surface over $\mathbb C(t)$.

\medskip
\noindent\textbf{Acknowledgment.} Part of this work was carried out while the first author was visiting the Vietnam Institute for Advanced Study in Mathematics (VIASM) through its Convergence Fellows Program. The authors thank VIASM for its support and hospitality. The first author is partially supported by a grant from the Simons Foundation.

\smallskip
\noindent\textbf{Disclosure of AI use.} OpenAI's ChatGPT was used as an assisted research tool in the preparation of this paper. Specifically, ChatGPT was used in determining greatest common divisors of maximal minors in Proposition \ref{prop:exact-gcd}, in computing primitive generators of rank-one kernels of the reflection blocks in Corollary \ref{cor:kernel-shifts}, and in the verification of the explicit pencils in Section~\ref{sec:models}. ChatGPT also assisted with language editing and reference checks.

\end{document}